\documentclass[11pt]{article}
\usepackage[usenames,dvipsnames,svgnames,table]{xcolor} 

\usepackage{kotex}
\usepackage{graphicx}
\usepackage{epsfig}
\usepackage{amssymb, amsmath, amsthm, mathtools}
\usepackage{verbatim}
\usepackage[authoryear]{natbib} 
\usepackage[affil-it]{authblk}
\usepackage{mathrsfs}
\usepackage{here}
\usepackage{multirow}
\usepackage{makecell}
\usepackage{tikz}
\usepackage{enumerate}
\usepackage[shortlabels]{enumitem}
\usepackage{yfonts}
\usepackage{comment} 
\usepackage{longtable}
\usepackage{physics} 

\usepackage[hidelinks]{hyperref} 

\renewcommand{\proofname}{\textbf{Proof}} 

\newtheorem{theorem}{Theorem}[section]
\newtheorem{lemma}[theorem]{Lemma}

\newtheorem{corollary}[theorem]{Corollary}

\newtheorem{remark}[theorem]{Remark}

\usepackage[normalem]{ulem}
\newif\ifrevision \revisiontrue
\newif\ifshowdeleted \showdeletedtrue
\ifrevision
  \colorlet{revcolor}{blue}
  \colorlet{delcolor}{gray}
  
  \ifshowdeleted
    \newcommand{\del}[1]{{\color{delcolor}\sout{#1}}}
    \newcommand{\delm}[1]{\text{\color{delcolor}\sout{$#1$}}}
    \newcommand{\deldisp}[1]{\par\smallskip\centerline{\color{delcolor}\sout{\mbox{$\displaystyle #1$}}}\smallskip\par\noindent\ignorespaces}
  \else
    \newcommand{\del}[1]{\ignorespaces}
    \newcommand{\delm}[1]{}
    \newcommand{\deldisp}[1]{\ignorespaces}
  \fi
\else
  \colorlet{revcolor}{black}
  
  \newcommand{\del}[1]{\ignorespaces}
  \newcommand{\delm}[1]{}
  \newcommand{\deldisp}[1]{\ignorespaces}
\fi

\makeatletter
\renewenvironment{proof}[1][\proofname]{%
  \par
  \normalfont
  \topsep6\p@\@plus6\p@\relax
  \trivlist
  \item[\hskip\labelsep\bfseries #1.]
}{%
  \endtrivlist
}
\makeatother

\newcommand{\ben}{\begin{enumerate}}
\newcommand{\een}{\end{enumerate}}

\everymath{\displaystyle}

\def\ci{\perp\!\!\!\perp}

\DeclareMathOperator{\argmin}{argmin}

\begin{document}
	
\title{The Bayesian Representer Theorem and its Characterization}

\author[1]{Jaeyong Lee}
\author[2]{Kyeongwon Lee}
\author[1]{Jeunghun Oh}
\author[3]{Seongmin Kim
           \thanks{Corresponding author: zlatjdals@ewha.ac.kr}}

\affil[1]{Department of Statistics, Seoul National University}
\affil[2]{Department of Statistics, Inha University}
\affil[3]{Human-Centered Artificial Intelligence Research Institute, Ewha Womans University}

\maketitle
 
\begin{abstract}
The classical representer theorem states that the solution to a penalized least-squares problem in a reproducing kernel Hilbert space is a linear combination of the kernel functions centered at the data points.
We establish its distributional counterpart for nonparametric regression with a Gaussian process prior, which we call the Bayesian representer theorem.
Decomposing the prior process into its conditional expectation given the values at the design points and the corresponding residual, we show that the posterior distribution factorizes into two independent parts: the posterior distribution of an $n$-dimensional component, which is a linear combination of the kernel functions, and the distribution of the residual component, which is not updated by the data and remains equal to its prior.
Taking posterior means recovers the classical representer theorem as a corollary.
We further show that, under mild conditions, the Bayesian representer theorem holds for every design if and only if the prior is a Gaussian process; that is, this property characterizes the Gaussian process.
Finally, we use the decomposition to analyze the limiting behavior of the posterior distribution as the prior variance tends to infinity, as the design points become dense, and as the prediction point moves away from the data.
Simulation studies corroborate the theoretical results.
\end{abstract}

\tableofcontents

\section{Introduction}

The representer theorem states that the minimizer of the penalized least-squares criterion $\sum_{i}(y_i-f(x_i))^2+\lambda\int (f'')^2$, which is the sum of the residual sum of squares and a roughness penalty, is represented as a finite sum of kernels.
\citet{schoenberg1964spline} showed that this minimizer is a natural cubic spline with knots at the data points, and \citet{reinsch1967smoothing} gave an algorithm for computing it.
Using reproducing kernel Hilbert spaces (RKHS; \citealp{aronszajn1950theory}),
\citet{kimeldorf1970correspondence, kimeldorf1971some} showed that, for a class of linear differential operators $L$, penalized least squares with penalty $\int (Lf)^2$ yields an $L$-spline.
They also showed that this solution is a linear combination of the Riesz representers $K(x_1,\cdot),\ldots,K(x_n,\cdot)$ of the evaluation functionals, and that it is the posterior mean when the prior for $f$ is a Gaussian process with the corresponding covariance kernel $K(\cdot, \cdot)$.
The classical representer theorem originates here.
\citet{wahba1978improper} showed that placing an improper prior on the polynomial part and a Gaussian process prior on the function part yields the smoothing spline as the posterior mean.
\citet{wahba1983bayesian} proposed Bayesian confidence intervals for smoothing splines based on the posterior covariance, and \citet{nychka1988bayesian} analyzed their frequentist coverage properties.
\citet{wahba1990spline} organized these theories into a systematic framework for spline models.

In machine learning, the representer theorem became a central tool in kernel methods with the development of regularization networks \citep{girosi1995regularization} and support vector machines \citep{vapnik1995nature}.
\citet{argyriou2009when} and \citet{dinuzzo2012representer} found necessary and sufficient conditions for the representer theorem to hold.
Finite-rank models that adopt the representer form $\sum_i\alpha_iK(x_i,\cdot)$ as the model from the outset have also been proposed; examples include the relevance vector machine \citep{tipping2001sparse} and the subset of regressors \citep{quinonero2005unifying}.
These models, however, exhibit the defect that the posterior variance of the latent function tends to zero as the prediction point moves away from the data \citep{rasmussen2005healing}, which suggests that the representer form alone cannot represent the entire posterior distribution.

In the geostatistics literature, the kriging predictor is likewise expressed as a linear combination of kernel functions \citep{chiles1999geostatistics}.
Matheron's update rule, long used in geostatistics, represents a posterior sample path as ``a prior sample path $+$ an update term that is a linear combination of the $K(x_i,\cdot)$,'' and \citet{wilson2021pathwise} gave a systematic account of this rule.

The representer theorem in the frequentist literature concerns a finite representation of the point estimator, while the Bayesian literature has mostly been formulated at the level of moments, such as the posterior mean and covariance.
Few studies have stated as a theorem that the posterior law of the stochastic process decomposes into a finite-dimensional component updated by the data and a component that retains its prior distribution, or have characterized the priors for which such a decomposition holds.

This paper studies the structure of the posterior distribution in nonparametric regression under a Gaussian process prior.
Decomposing the prior process $f$ into its conditional expectation $f_1=\mathrm{E}[f\mid F]$ and the residual $f_2=f-f_1$, where $F$ denotes the vector of function values at the design points, we show that the two components are independent under the prior (Lemma~\ref{lem:decomp}).
The conditional expectation $f_1$ has the representer form.
Consequently, the posterior distribution factorizes as $\pi(d\alpha,df_2\mid y)=\pi(d\alpha\mid y)\,\pi(df_2)$ (Theorem~\ref{thm:bayesrep}), where $\alpha$ denotes the coefficient vector of $f_1$ in this representation.
That is, the data update only the distribution of the $n$-dimensional coefficient $\alpha$, while the infinite-dimensional component $f_2$ retains its prior distribution.
Since this result is the distributional counterpart of the classical representer theorem, which states that the solution of penalized least squares is a linear combination of $K(x_1,\cdot),\ldots,K(x_n,\cdot)$, we call it the Bayesian representer theorem; taking posterior means yields the classical representer theorem as a corollary (Corollary~\ref{cor:postmean}).
We then examine, for general priors with only finite second moments, how essential Gaussianity is to this structure.
For the residual $f_2 = f - \mathrm{E}[f\mid F]$, the posterior factorization is equivalent to the independence of $f_2$ and $F$ (Theorem~\ref{thm:factorization}).
Moreover, if we require that the posterior factorization hold simultaneously for all designs, not just for a single design, and that
$\mathrm{E}[f\mid F]$ have the representer form, then under mild conditions on the covariance, the Gaussian process is the only such prior (Theorem~\ref{thm:gaussian-char}).
Finally, we use this decomposition to analyze the limiting behavior of the posterior distribution.
As the prior variance parameter $\tau^2\to\infty$, the posterior distribution of the representer component $f_1$ converges to the posterior distribution under a flat prior on $\alpha$, and the posterior mean converges to the minimum-norm interpolant of the observed responses,
whereas the variance of $f_2(t)$ diverges at every point outside the design set (Theorem~\ref{thm:flatlimit}).
As the design points become dense, the residual kernel $K_2^{(n)}$ converges uniformly to zero, and the 2-Wasserstein distance between the posterior distribution and the posterior distribution of $f_1^{(n)}$ tends to zero (Theorem~\ref{thm:infill}).
We also show that, in finite-rank models that assume the representer form for $f$ from the outset, the posterior variance converges to zero as the prediction point moves away from the data, and we explain this phenomenon through the Bayesian representer theorem (Section~\ref{sec:away}).

The first contribution of this paper is that it extends the representer theorem from a statement about point estimators to a statement about the entire posterior distribution.
It was known that the posterior mean is expressed as finite linear combinations of the $K(x_i,\cdot)$, but this paper explicitly separates, at the level of the law of the stochastic process, the part updated by the data from the part that is not.
Second, we characterize the priors for which the posterior decomposition holds beyond the class of Gaussian processes: we show that the Gaussian process is the only prior for which the Bayesian representer theorem holds for every design.
Third, the decomposition in the Bayesian representer theorem has direct implications for uncertainty quantification.
The posterior variance decomposes into the posterior variance of the representer component and the residual variance $\tau^2 K_2(t,t)$, where the latter represents the prior uncertainty about the part that the data cannot inform.
The residual has zero posterior mean, so omitting it is harmless for point estimation, but finite-rank models that discard it can underestimate the posterior variance.
Fourth, the same decomposition serves as a tool for analyzing, within a single framework, distinct limiting regimes: the limit of the prior variance, the densification of the design points, and prediction points far from the data.

The paper is organized as follows.
In Section~\ref{sec:bayesrep}, we establish the prior decomposition under a Gaussian process prior (Lemma~\ref{lem:decomp}) and present the Bayesian representer theorem (Theorem~\ref{thm:bayesrep}), together with the classical representer theorem as its corollary (Corollary~\ref{cor:postmean}).
In Section~\ref{sec:characterization}, we weaken the Gaussian assumption to the existence of second moments, define the intrinsic decomposition, give a necessary and sufficient condition for the posterior factorization (Theorem~\ref{thm:factorization}), and show that the Gaussian process is the only prior for which the Bayesian representer theorem holds for every design (Theorem~\ref{thm:gaussian-char}).
Section~\ref{sec:limits} studies limiting properties of the posterior distribution: Section~\ref{sec:diffuse} treats the case in which the prior variance tends to infinity, Section~\ref{sec:infill} the case in which the design points become dense, and Section~\ref{sec:away} the case in which the prediction point moves away from the data, where we also analyze the deficiency in the posterior variance of finite-rank models.
In Section~\ref{sec:simulation}, we visualize the decomposition of posterior sample paths and posterior variances through simulation, and compare the coverage of credible intervals and the predictive performance of the Gaussian process model and finite-rank models separately over the data region, a gap, and the extrapolation region.
Section~\ref{sec:discussion} summarizes the results and discusses open problems.
Some auxiliary results and proofs are deferred to the Appendix.

\subsection{Notation}

The sets of real numbers and natural numbers are denoted by $\mathbb{R}$ and $\mathbb{N}$, respectively.
Let $p, n, m, k \in \mathbb{N}$, and assume that $\mathcal{X} \subset \mathbb{R}^p$.
We write $f \sim GP(\mu, K)$ when a random function $f$ follows a Gaussian process with mean function $\mu$ and covariance function $K$.
The $k$-variate normal distribution with mean $\mu \in \mathbb{R}^k$ and covariance matrix $\Sigma \in \mathbb{R}^{k\times k}$ is denoted by $N_k(\mu, \Sigma)$.
Convergence in distribution is denoted by $\rightsquigarrow$.
Let $e_j$ denote the $j$th standard unit vector in $\mathbb{R}^n$, whose $j$th element is 1 and whose other elements are 0.
For random variables $X$ and $Y$ and a random function $f$, independence is denoted by $X \ci Y$ or $X \ci f$, and equality in distribution of $X$ and $Y$ is denoted by $X \stackrel{d}{=} Y$.
For a vector $F$ and a matrix $A$, $F_i$ denotes the $i$th element of $F$ and $A_{ij}$ the $(i,j)$th element of $A$.
For a random element $X$, let $P_X$ denote its distribution, and let $\mathcal{L}(X\mid Y)$ denote the conditional distribution of $X$ given $Y$.
Finally, $C(\mathcal{X})$ denotes the set of continuous real-valued functions on $\mathcal{X}$, equipped with the supremum norm $\|g\|_\infty=\sup_{t\in\mathcal{X}}|g(t)|$.

\section{Bayesian Representer Theorem}
\label{sec:bayesrep}

In this section we state and prove the Bayesian representer theorem under a Gaussian process prior on the regression function.

Let $\mathcal{X} \subset \mathbb{R}^p$, and let $f$ be a real-valued function on $\mathcal{X}$.
We observe pairs $(x_i, y_i) \in \mathcal{X} \times \mathbb{R}$, $i = 1, \ldots, n$, from the nonparametric regression model
\begin{equation}
y_i = f(x_i) + \varepsilon_i, \qquad
\varepsilon_i \overset{iid}{\sim} N(0, \sigma^2), \qquad i = 1, \ldots, n.
\label{eq:model}
\end{equation}
We write $\varepsilon = (\varepsilon_1, \ldots, \varepsilon_n)^{\top}$ and $y = (y_1, \ldots, y_n)^{\top}$.
Throughout, we assume that the design points $x_1, \ldots, x_n$ are distinct, that the error variance $\sigma^2 > 0$ is known, and that $\varepsilon$ is independent of $f$.

As a prior for $f$, we consider
\begin{equation}
f \sim GP(0, \tau^2 K),
\label{eq:prior}
\end{equation}
where $\tau^2 > 0$ and $K : \mathcal{X} \times \mathcal{X} \to \mathbb{R}$ is a strictly positive definite kernel.
Let $\mathcal{H}_K$ denote the RKHS associated with $K$.
We define the penalty parameter
\begin{equation*}
\lambda = \frac{\sigma^2}{\tau^2}.
\end{equation*}

Since the design points are distinct and $K$ is strictly positive definite, the Gram matrix
\[
G = \big( K(x_i, x_j) \big)_{i,j=1}^{n}
\]
is symmetric and positive definite.
For each $t \in \mathcal{X}$, define
\[
k_t = \big( K(t, x_1), \ldots, K(t, x_n) \big)^{\top} \in \mathbb{R}^n.
\]
Note that
\begin{equation}
k_{x_j} = G e_j, \qquad j = 1, \ldots, n.
\label{eq:kcol}
\end{equation}

Let $F = \big( f(x_1), \ldots, f(x_n) \big)^{\top}$ and define
\begin{equation*}
\alpha = G^{-1} F \in \mathbb{R}^n.
\end{equation*}
Since $F \sim N_n(0, \tau^2 G)$, we have $\alpha \sim N_n(0, \tau^2 G^{-1})$.

We decompose $f$ into two parts, $f = f_1 + f_2$, where
\begin{equation}
f_1(t) = \sum_{i=1}^{n} \alpha_i K(x_i, t) = k_t^{\top} \alpha,
\qquad
f_2(t) = f(t) - f_1(t), \qquad t \in \mathcal{X}.
\label{eq:f1f2}
\end{equation}
By Lemma~\ref{lem:decomp}(ii) below, $f_2$ is independent of $\alpha$.
Since $F=G\alpha$ is a deterministic function of $\alpha$, $f_2$ is also independent of $F$.
It follows that
\[
\mathrm{E}[f(t)\mid F]
=
f_1(t)+\mathrm{E}[f_2(t)\mid F]
=
f_1(t)+\mathrm{E}[f_2(t)]
=
f_1(t).
\]
Therefore, $f_1$ is the conditional expectation of $f$ given $F$.

We first establish the distributional properties of the prior decomposition.

\begin{lemma}[Prior decomposition]
\label{lem:decomp}
Assume \eqref{eq:model} and \eqref{eq:prior}.
Then the following hold.
\begin{enumerate}[(i)]
\item (Interpolation)
$f_1(x_j) = f(x_j)$ and $f_2(x_j) = 0$ for $j = 1, \ldots, n$.
\item (Independence) $f_2 \ci \alpha$, $\alpha \sim N_n(0, \tau^2 G^{-1})$, and
$f_2 \sim GP(0, \tau^2 K_2)$, where
\begin{equation*}
K_2(s,t) = K(s,t) - k_s^{\top} G^{-1} k_t.
\end{equation*}
\item (Covariance decomposition)
$\tau^2 K(s,t) = \tau^2 k_s^{\top} G^{-1} k_t + \tau^2 K_2(s,t)$ for all $s, t \in \mathcal{X}$.
\end{enumerate}
\end{lemma}

Lemma~\ref{lem:decomp} is a standard result: $f_1(t)$ and $\tau^2 K_2(s,t)$ are the conditional mean and covariance of $f$ given $F$, i.e.\ the noise-free Gaussian process predictive distribution \citep[Section~2.2]{rasmussen2006gaussian}.
We include a short proof for completeness.

\begin{proof}
(i) For $j = 1, \ldots, n$, by \eqref{eq:kcol},
\[
f_1(x_j) = k_{x_j}^{\top} \alpha = ( G e_j )^{\top} G^{-1} F
= e_j^{\top}  F =  f(x_j),
\]
and hence $f_2(x_j) = f(x_j) - f_1(x_j) = 0$.

(ii) Fix $m \in \mathbb{N}$ and $t_1, \ldots, t_m \in \mathcal{X}$.
Note that the vector
\[
\big( f(t_1), \ldots, f(t_m), f(x_1), \ldots, f(x_n) \big)^{\top}
\]
is multivariate normal.

For each $t \in \mathcal{X}$,
\begin{align*}
\mathrm{Cov}\big( f_2(t), F \big)
&= \mathrm{Cov}\big( f(t) - f_1(t), F \big) \\
&= \mathrm{Cov}\big( f(t), F \big) - \mathrm{Cov}\big( f_1(t), F \big) \\
&= \tau^2 k_t^{\top} - \mathrm{Cov}\big( k_t^{\top} G^{-1} F, F \big) \\
&= \tau^2 k_t^{\top} - k_t^{\top} G^{-1} ( \tau^2 G ) = 0,
\end{align*}
where the third equality uses $\mathrm{Cov}\big( f(t), F \big) = \tau^2 k_t^{\top}$.
Since $\big( f_2(t_1), \ldots, f_2(t_m), F^{\top} \big)^{\top}$ is jointly normal and the cross-covariances vanish, we conclude
\[
\big( f_2(t_1), \ldots, f_2(t_m) \big) \ci F.
\]
As $\alpha = G^{-1} F$ is a function of $F$, it follows that $\big( f_2(t_1), \ldots, f_2(t_m) \big) \ci \alpha$.
Since $m$ and $t_1, \ldots, t_m$ were arbitrary, $f_2 \ci \alpha$.

Next,
\begin{align*}
\mathrm{Cov}\big( f_2(s), f_2(t) \big)
&= \mathrm{Cov}\big( f(s) - k_s^{\top} G^{-1} F,\;
f(t) - k_t^{\top} G^{-1} F \big) \\
&= \tau^2 K(s,t) - \tau^2 k_s^{\top} G^{-1} k_t
- \tau^2 k_s^{\top} G^{-1} k_t
+ k_s^{\top} G^{-1} ( \tau^2 G ) G^{-1} k_t \\
&= \tau^2 \big[ K(s,t) - k_s^{\top} G^{-1} k_t \big]
= \tau^2 K_2(s, t).
\end{align*}
Since $f_2(t) = f(t) - k_t^{\top} G^{-1} F$ is a linear combination of mean-zero random variables, $\mathrm{E}\, f_2(t) = 0$.
Together with the joint normality, this shows $f_2 \sim GP(0, \tau^2 K_2)$.

(iii)
By definition, $f_1=k_{\cdot}^{\top}\alpha$, where $k_{\cdot}=(K(x_1,\cdot),\ldots,K(x_n,\cdot))^\top$.
Since $\alpha$ and $f_2$ are independent by (ii), $f_1$ and $f_2$ are independent; in particular, $\mathrm{Cov}\big(f_1(s),f_2(t)\big)=0$.
Since
\[
\mathrm{Cov}\big( f_1(s), f_1(t) \big)
= \tau^2 k_s^{\top} G^{-1} k_t,
\]
we obtain
\[
\tau^2 K(s,t)
= \mathrm{Cov}\big( f_1(s) + f_2(s),\, f_1(t) + f_2(t) \big)
= \tau^2 k_s^{\top} G^{-1} k_t + \tau^2 K_2(s,t).
\]
This completes the proof. \qed
\end{proof}

We are now in a position to prove the Bayesian representer theorem, which states that the posterior distribution of $f$ factorizes as
\[
\pi( d\alpha, df_2 \mid y ) = \pi( d\alpha \mid y )\, \pi( df_2 ). 
\]
The precise statement is given in Theorem \ref{thm:bayesrep} below.
Note that $f$ is determined by the pair $( \alpha, f_2 )$ through \eqref{eq:f1f2}.
Thus, in passing from the prior to the posterior, only $\alpha$ is updated, while the distribution of $f_2$ coincides with its prior distribution.

\begin{theorem}[Bayesian representer theorem]
\label{thm:bayesrep}
Assume \eqref{eq:model} and \eqref{eq:prior}.
Then
\[
\big( f(t),\, t \in \mathcal{X} \big) \,\big|\, y
\;\overset{d}{=}\;
\big( k_t^{\top} \alpha + f_2(t),\, t \in \mathcal{X} \big) \,\big|\, y,
\]
where
\[
\alpha \mid y \sim N_n( m_\lambda, U_\lambda ),
\qquad
f_2 \mid y \overset{d}{=} f_2 \sim GP( 0, \tau^2 K_2 ),
\]
$\alpha$ and $f_2$ are conditionally independent given $y$, and
\[
m_\lambda = ( G + \lambda I )^{-1} y,
\qquad
U_\lambda = \sigma^2 \big[ G ( G + \lambda I ) \big]^{-1}
= \tau^2 \lambda \big[ G ( G + \lambda I ) \big]^{-1}.
\]
\end{theorem}

\begin{proof}
Fix $m \in \mathbb{N}$ and $t_1, \ldots, t_m \in \mathcal{X}$, and write $f_2^{(m)} = \big( f_2(t_1), \ldots, f_2(t_m) \big)$.
By Lemma \ref{lem:decomp}(ii), $\alpha \ci f_2^{(m)}$ and $\varepsilon \ci ( \alpha, f_2^{(m)} )$ because $\varepsilon \ci f$.
These imply that the three random elements $\alpha$, $f_2^{(m)}$, and $\varepsilon$ are mutually independent.
Since $F=G\alpha$, we have $y=G\alpha+\varepsilon$, which is a function of $(\alpha,\varepsilon)$, and therefore
\[
( \alpha, y ) \ci f_2^{(m)}.
\]
This implies that, given $y$, the vector $\alpha$ and $f_2^{(m)}$ are conditionally independent and
\[
f_2 \mid y \overset{d}{=} f_2 \sim GP( 0, \tau^2 K_2 ).
\]

It remains to derive the posterior distribution of $\alpha$.
The prior of $\alpha$ is $N_n( 0, \tau^2 G^{-1} )$ and $y \mid \alpha \sim N_n( G \alpha, \sigma^2 I )$.
By Bayes' theorem,
\[
\pi( \alpha \mid y )
\propto \exp\left\{
- \frac{1}{2 \tau^2}\, \alpha^{\top} G \alpha
- \frac{1}{2 \sigma^2}\, \| y - G \alpha \|^2
\right\}.
\]
Completing the square in the exponent gives the precision matrix
\[
U_\lambda^{-1}
= \frac{1}{\tau^2} G + \frac{1}{\sigma^2} G^2
= \frac{1}{\sigma^2} \Big( \frac{\sigma^2}{\tau^2} G + G^2 \Big)
= \frac{1}{\sigma^2}\, G\, ( \lambda I + G )
\]
and the mean is
\[
m_\lambda
= U_\lambda \cdot \frac{1}{\sigma^2}\, G y
= \sigma^2 ( G + \lambda I )^{-1} G^{-1} \cdot \frac{1}{\sigma^2}\, G y
= ( G + \lambda I )^{-1} y.
\]
Therefore $\alpha \mid y \sim N_n( m_\lambda, U_\lambda )$.
This completes the proof. \qed
\end{proof}

Theorem~\ref{thm:bayesrep} is implicit in the Gaussian process literature.
The posterior mean and covariance functions admit a finite parametrization in terms of the kernel $K$ and the functions $K(x_1,\cdot),\ldots,K(x_n,\cdot)$ \citep[Lemma~1]{csato2002sparse}; and the representation $k_\cdot^\top\alpha+f_2$ can be derived from the pathwise update formula of \citet{wilson2021pathwise}.
Theorem~\ref{thm:bayesrep} makes this structure explicit: $\alpha$ and $f_2$ are conditionally independent given $y$, and the data update only the finite-dimensional component $\alpha$.

We call Theorem~\ref{thm:bayesrep} the Bayesian representer theorem because it is a distributional counterpart of the classical representer theorem \citep{kimeldorf1971some}, which states that the minimizer of the penalized least-squares criterion \eqref{eq:krr} below is a linear combination of $K(x_1,\cdot),\ldots,K(x_n,\cdot)$.
Analogously, Theorem~\ref{thm:bayesrep} states that the posterior of $f$ decomposes into a data-dependent part, which is a linear combination of $K(x_1,\cdot),\ldots,K(x_n,\cdot)$, and a data-independent part, whose distribution is not updated by the data.

The Bayesian version carries more information than the classical one.
First, it describes the whole posterior rather than a single estimate, and in particular it quantifies uncertainty.
Second, the Bayesian version explicitly shows the decomposition of the posterior into data-dependent and data-independent parts.

As a corollary of Theorem \ref{thm:bayesrep}, we state that the posterior mean coincides with the solution of the penalized least-squares problem in the classical representer theorem.

\begin{corollary}[Posterior mean]
\label{cor:postmean}
Assume \eqref{eq:model} and \eqref{eq:prior}.
Then the posterior mean is
\[
\hat{f}(t) := \mathrm{E}\big[ f(t) \mid y \big]
= k_t^{\top} ( G + \lambda I )^{-1} y,
\]
and $\hat{f} \in \mathrm{span}\{ K(x_1, \cdot), \ldots, K(x_n, \cdot) \}$.
Furthermore, $\hat{f}$ is the unique minimizer of the penalized least-squares criterion:
\begin{equation}
\hat{f} = \argmin_{g \in \mathcal{H}_K}\;
\sum_{i=1}^{n} \big( y_i - g(x_i) \big)^2
+ \lambda\, \| g \|_{\mathcal{H}_K}^2.
\label{eq:krr}
\end{equation}
\end{corollary}

The proof is given in the Appendix.

Theorem~\ref{thm:bayesrep} also describes the properties of models in which $f$ is assumed to have the representer form from the outset.
In model~\eqref{eq:model}, the specification
\begin{equation}
f(t) = k_t^\top \alpha, \qquad \alpha \sim N_n(0, \Sigma_\alpha)
\label{eq:finite-rank}
\end{equation}
defines a finite-rank model.
In this model, $f$ lies in $\mathrm{span}\{K(x_1,\cdot),\ldots,K(x_n,\cdot)\}$, so its prior covariance has rank at most $n$.
Two widely used models correspond to the following choices of $\Sigma_\alpha$.
\begin{enumerate}[(i)]
\item Subset of regressors ({SoR}) \citep{quinonero2005unifying}:
$\Sigma_\alpha = \tau^2 G^{-1}$.
SoR generally uses $m \le n$ inducing points, whereas in this paper we use all design points as inducing points.
\item Relevance vector machine ({RVM}) \citep{tipping2001sparse}:
$\Sigma_\alpha = \mathrm{diag}(a_1,\ldots,a_n)^{-1}$, and the precision parameters $a_i$ are estimated by type-II maximum likelihood.
The original model of \citet{tipping2001sparse} includes an intercept, but we omit it in this paper.
\end{enumerate}

\begin{remark}
\label{rem:sor}
In the SoR model, the prior distribution $N_n(0, \tau^2 G^{-1})$ of $\alpha$ coincides with the distribution of $\alpha = G^{-1}F$ under the GP model (Lemma~\ref{lem:decomp}(ii)), and in both models the likelihood depends on $\alpha$ only through $F = G\alpha$.
Therefore, $\alpha \mid y \sim N_n(m_\lambda, U_\lambda)$ also holds under the SoR model, and the posterior distribution of $f$ under the SoR model coincides with that of the representer component $f_1 = k_\cdot^\top \alpha$ under the GP model.
In particular, the two models have the same posterior mean (Corollary~\ref{cor:postmean}), and their posterior variances satisfy
\[
\operatorname{Var}_{\mathrm{GP}}\big(f(t) \mid y\big)
= \operatorname{Var}_{\mathrm{SoR}}\big(f(t) \mid y\big) + \tau^2 K_2(t,t),
\qquad
\operatorname{Var}_{\mathrm{SoR}}\big(f(t) \mid y\big) = k_t^\top U_\lambda k_t.
\]
Thus, the SoR posterior is obtained from the GP posterior by removing exactly the residual component $f_2$, which is not updated by the data.
Conversely, adding an independent residual component $f_2 \sim GP(0, \tau^2 K_2)$ to the SoR posterior recovers the GP posterior.
\end{remark}

\section{A Characterization of the Bayesian Representer Theorem}
\label{sec:characterization}

In this section we investigate to what extent the Gaussianity of the prior process is essential to the Bayesian representer theorem (Theorem \ref{thm:bayesrep}).
Throughout this section, we replace the Gaussian process prior \eqref{eq:prior} by the following assumptions.

\medskip
\noindent ({\bf A1}) The prior process $f = ( f(t),\, t \in \mathcal{X} )$
has finite second moments, $\mathrm{E}\,[ f(t)^2] < \infty$ for all $t \in \mathcal{X}$.
Define
\[
f_1(t) := \mathrm{E}\big[ f(t) \mid F \big],
\qquad
f_2(t) := f(t) - f_1(t),
\qquad t \in \mathcal{X}.
\]
We call this decomposition the intrinsic decomposition.
\medskip

When $f$ has the Gaussian process prior in \eqref{eq:prior}, $f_1(t)$ is a linear function of $F$, namely $f_1(t) = k_t^{\top} G^{-1} F$, but in general $f_1(t)$ may be a nonlinear function of $F$.
Without Gaussianity, the interpolation property continues to hold, but the independence of $f_1$ and $f_2$ fails in general; what survives is orthogonality, a property weaker than independence.
The following lemma states these results.

\begin{lemma}
\label{lem:always}
Assume \eqref{eq:model} and (A1).
Then the following hold.
\begin{enumerate}[(i)]
\item (Interpolation) $f_1(x_j) = f(x_j)$ and $f_2(x_j) = 0$ a.s.\ for all
$j = 1, \ldots, n$.
\item (Orthogonality) For every $t \in \mathcal{X}$,
$\mathrm{E}\big[ f_2(t) \mid F \big] = 0$, and for every measurable function $h : \mathbb{R}^n \to \mathbb{R}$ with $h(F) \in L^2$,
\[
\mathrm{Cov}\big( f_2(t),\, h(F) \big) = 0.
\]
In particular, $\mathrm{Cov}\big( f_1(s), f_2(t) \big) = 0$ for all $s, t \in \mathcal{X}$.
\end{enumerate}
\end{lemma}

\begin{proof}
(i) Since $f(x_j)$ is an element of $F$, $f_1(x_j) = \mathrm{E}\big[ f(x_j) \mid F \big] = f(x_j)$ a.s., and hence $f_2(x_j) = 0$ a.s.

(ii) First,
\[
\mathrm{E}\big[ f_2(t) \mid F \big]
= \mathrm{E}\big[ f(t) \mid F \big] - f_1(t) = 0.
\]
By (A1) and Jensen's inequality, $f_1(t)\in L^2$, and hence $f_2(t)\in L^2$.
Therefore, if $h(F)\in L^2$, the Cauchy--Schwarz inequality gives
\[
\mathrm{E}\big[|f_2(t)h(F)|\big]
\le
\big\{\mathrm{E}[f_2(t)^2]\big\}^{1/2}
\big\{\mathrm{E}[h(F)^2]\big\}^{1/2}
<\infty.
\]
Thus, by the law of iterated expectations and the identity above,
\[
\mathrm{E}\big[ f_2(t)\, h(F) \big]
= \mathrm{E}\Big[ \mathrm{E}\big[ f_2(t) \mid F \big]\, h(F) \Big] = 0.
\]
Since $\mathrm{E}\, f_2(t) = 0$, the covariance also vanishes.
Finally, $f_1(s)$ is $\sigma(F)$-measurable and $f_1(s) \in L^2$, and hence $\mathrm{Cov}\big( f_1(s), f_2(t) \big) = 0$ as well. \qed
\end{proof}

The following theorem establishes a necessary and sufficient condition under which the posterior distribution factorizes as
\[
\pi(df_1,df_2\mid y) = \pi(df_1\mid y)\pi(df_2).
\]
Under the Gaussianity assumption, \(f_1(t)=k_t^\top\alpha\), and hence the distribution of \(f_1\) is completely determined by that of \(\alpha\).
Here, however, we require only the existence of second moments.

\begin{theorem}[Characterization of posterior factorization]
\label{thm:factorization}
Assume \eqref{eq:model} and (A1).
Then the following are equivalent.
\begin{enumerate}[(i)]
\item $f_2 \ci F$.
\item $f_2 \ci ( f_1, y )$.
\item (Posterior factorization)
\[
f_1 \ci f_2 \mid y
\qquad \text{and} \qquad
f_2 \mid y \overset{d}{=} f_2,
\qquad \text{for } P_y\text{-almost every } y.
\]
\end{enumerate}
\end{theorem}

\begin{proof}
(i) $\Rightarrow$ (ii): Since $f_1$ is a function of $F$ and $y = F + \varepsilon$, it suffices to show $f_2 \ci ( F, \varepsilon )$.
To this end, fix $m \in \mathbb{N}$ and $t_1, \ldots, t_m \in \mathcal{X}$, and let $\psi( f_2 ) := \psi\big( f_2(t_1), \ldots, f_2(t_m) \big)$ and $\varphi( F, \varepsilon )$ be arbitrary bounded measurable functions.
It suffices to show
\[
\mathrm{E}\big[ \psi( f_2 )\, \varphi( F, \varepsilon ) \big]
= \mathrm{E}\big[ \psi( f_2 ) \big]\,
\mathrm{E}\big[ \varphi( F, \varepsilon ) \big].
\]
Note
\begin{align*}
\mathrm{E}\Big( \psi( f_2 )\, \varphi( F, \varepsilon ) \Big)
&= \mathrm{E}\Big[ \mathrm{E}\Big( \psi( f_2 )\, \varphi( F, \varepsilon )
\;\Big|\; \varepsilon \Big) \Big] \\
&= \mathrm{E}\Big[ \mathrm{E}\Big( \psi( f_2 ) \;\Big|\; \varepsilon \Big)\,
\mathrm{E}\Big( \varphi( F, \varepsilon ) \;\Big|\; \varepsilon \Big) \Big] \\
&= \mathrm{E}\Big[ \mathrm{E}\Big( \psi( f_2 ) \Big)\,
\mathrm{E}\Big( \varphi( F, \varepsilon ) \;\Big|\; \varepsilon \Big) \Big] \\
&= \mathrm{E}\Big( \psi( f_2 ) \Big)\,
\mathrm{E}\Big[ \mathrm{E}\Big( \varphi( F, \varepsilon ) \;\Big|\;
\varepsilon \Big) \Big] \\
&= \mathrm{E}\Big( \psi( f_2 ) \Big)\,
\mathrm{E}\Big( \varphi( F, \varepsilon ) \Big).
\end{align*}
The second equality holds by $\varepsilon \ci f$ and assumption (i).
The third equality holds because $f_2 \ci \varepsilon$, again by $\varepsilon \ci f$.
The last equality holds by the law of iterated expectations.
Therefore (ii) holds.

(ii) $\Rightarrow$ (iii): It suffices to show that for all $l, m \in \mathbb{N}$, $s_1, \ldots, s_l, t_1, \ldots, t_m \in \mathcal{X}$, and bounded measurable functions $\omega : \mathbb{R}^l \to \mathbb{R}$, $\psi : \mathbb{R}^m \to \mathbb{R}$,
\begin{equation}\label{eq:1}
\begin{aligned}
&\mathrm{E}\Big[
  \omega\big(f_1(s_1), \ldots, f_1(s_l)\big)\,
  \psi\big(f_2(t_1), \ldots, f_2(t_m)\big)
  \;\Big|\; y \Big] \\
&\quad= \mathrm{E}\Big[
  \omega\big(f_1(s_1), \ldots, f_1(s_l)\big) \;\Big|\; y \Big]
  \cdot \mathrm{E}\Big[
  \psi\big(f_2(t_1), \ldots, f_2(t_m)\big) \Big]
  \quad \text{a.s.}
\end{aligned}
\end{equation}
Indeed, taking $\omega \equiv 1$ in \eqref{eq:1} yields $f_2 \mid y \overset{d}{=} f_2$; and substituting $\mathrm{E}\big[ \psi\big( f_2(t_1), \ldots, f_2(t_m) \big) \mid y \big]$ for $\mathrm{E}\big[ \psi\big( f_2(t_1), \ldots, f_2(t_m) \big) \big]$ on the right-hand side of \eqref{eq:1}, which is justified by the case $\omega \equiv 1$, yields $f_1 \ci f_2 \mid y$.

We now prove \eqref{eq:1}.
Write $\omega( f_1 ) := \omega\big( f_1(s_1), \ldots, f_1(s_l) \big)$ and $\psi( f_2 ) := \psi\big( f_2(t_1), \ldots, f_2(t_m) \big)$.
By the definition of conditional expectation, it suffices to show that for every bounded measurable $\chi : \mathbb{R}^n \to \mathbb{R}$,
\[
\mathrm{E}\Big[ \mathrm{E}\big( \omega( f_1 ) \mid y \big)\,
\mathrm{E}\big( \psi( f_2 ) \big)\, \chi( y ) \Big]
= \mathrm{E}\Big[ \omega( f_1 )\, \psi( f_2 )\, \chi( y ) \Big].
\]
We compute
\begin{align*}
\mathrm{E}\Big[ \omega( f_1 )\, \psi( f_2 )\, \chi( y ) \Big]
&= \mathrm{E}\big( \psi( f_2 ) \big)\,
\mathrm{E}\big( \omega( f_1 )\, \chi( y ) \big) \\
&= \mathrm{E}\big( \psi( f_2 ) \big)\,
\mathrm{E}\big( \mathrm{E}( \omega( f_1 ) \mid y )\, \chi( y ) \big) \\
&= \mathrm{E}\big( \mathrm{E}( \psi( f_2 ) )\,
\mathrm{E}( \omega( f_1 ) \mid y )\, \chi( y ) \big).
\end{align*}
The first equality holds by (ii) and the second equality holds by the law of iterated expectations.
This proves \eqref{eq:1}, and therefore (iii).

(iii) $\Rightarrow$ (i): By Lemma \ref{lem:always}(i), $F = \big( f(x_1), \ldots, f(x_n) \big)^{\top} = \big( f_1(x_1), \ldots, f_1(x_n) \big)^{\top}$, so (iii) implies $F \ci f_2 \mid y$.
For arbitrary $m \in \mathbb{N}$, $t_1, \ldots, t_m \in \mathcal{X}$, and bounded measurable functions $\psi : \mathbb{R}^m \to \mathbb{R}$ and $h : \mathbb{R}^n \to \mathbb{R}$, we compute
\begin{align*}
\mathrm{E}\big[ \psi( f_2 )\, h( F ) \big]
&= \mathrm{E}\Big[ \mathrm{E}\Big( \psi( f_2 )\, h( F ) \;\Big|\; y \Big)
\Big] \\
&= \mathrm{E}\Big[ \mathrm{E}\Big( \psi( f_2 ) \;\Big|\; y \Big)\,
\mathrm{E}\Big( h( F ) \;\Big|\; y \Big) \Big] \\
&= \mathrm{E}\Big[ \mathrm{E}\Big( \psi( f_2 ) \Big)\,
\mathrm{E}\Big( h( F ) \;\Big|\; y \Big) \Big] \\
&= \mathrm{E}\Big( \psi( f_2 ) \Big)\,
\mathrm{E}\Big[ \mathrm{E}\Big( h( F ) \;\Big|\; y \Big) \Big] \\
&= \mathrm{E}\Big( \psi( f_2 ) \Big)\, \mathrm{E}\Big( h( F ) \Big).
\end{align*}
The first and last equalities hold by the law of iterated expectations.
The second equality follows from $F \ci f_2 \mid y$.
The third equality follows from $f_2 \mid y \overset{d}{=} f_2$ in (iii).
This completes the proof.
\qed
\end{proof}

\medskip
Theorem~\ref{thm:factorization} concerns a single design.
The next theorem shows that posterior factorization and the linear representer form of the conditional mean characterize the Gaussian process when both hold for every design.
To this end, we use notation that makes the design explicit.
A finite set $D = \{ x_1, \ldots, x_n \} \subset \mathcal{X}$ of distinct points is called a design, and we set
\[
F_D = \big( f(x_1), \ldots, f(x_n) \big)^{\top}, \quad
G_D = \big( K(x_i, x_j) \big)_{i,j=1}^{n}, \quad
k_{t,D} = \big( K(t, x_1), \ldots, K(t, x_n) \big)^{\top},
\]
\[
f_1^D(t) = \mathrm{E}\big[ f(t) \mid F_D \big], \qquad
f_2^D(t) = f(t) - f_1^D(t), \qquad t \in \mathcal{X}.
\]
The observations at the design $D$ are $y_D = F_D + \varepsilon_D$ with $\varepsilon_D \sim N_n(0, \sigma^2 I)$ and $\varepsilon_D \ci f$.
In addition to (A1), we assume the following.

\medskip
\noindent ({\bf A2}) $\mathcal{X}$ contains at least two points, and for all
$s, t \in \mathcal{X}$, $\mathrm{E}\, f(t) = 0$ and $\mathrm{Cov}\big( f(s), f(t) \big) = \tau^2 K(s,t)$, where $\tau^2 > 0$, $K$ is strictly positive definite, and $K(s,t) \neq 0$ for all $s, t \in \mathcal{X}$.
\medskip

Assumption (A2) is a condition on the second moments of $f$ only; it imposes nothing on the shape of the distribution.
If the design $D$ consists of distinct points, then $G_D$ is positive definite because $K$ is strictly positive definite, and $\mathrm{Cov}(F_D) = \tau^2 G_D$.

\begin{theorem}[Characterization of the Gaussian process]
\label{thm:gaussian-char}
Assume \eqref{eq:model}, (A1), and (A2).
Then the following are equivalent.
\begin{enumerate}[(a)]
\item $f \sim GP(0, \tau^2 K)$.
\item The Bayesian representer theorem holds for every design; that is, for every
$n \geq 1$ and every design $D = \{ x_1, \ldots, x_n \} \subset \mathcal{X}$ consisting of distinct points, the following two properties hold.
\begin{enumerate}[({R}1)]
\item (Representer form) For every $t \in \mathcal{X}$, $f_1^D(t) = k_{t,D}^{\top} \alpha_D$,
where $\alpha_D := G_D^{-1} F_D$.
That is, $f_1^D$ is a linear combination of $K(x_1, \cdot), \ldots, K(x_n, \cdot)$.
\item (Posterior factorization) For $P_{y_D}$-almost every $y_D$,
$f_1^D \ci f_2^D \mid y_D$ and $f_2^D \mid y_D \overset{d}{=} f_2^D$.
\end{enumerate}
\end{enumerate}
\end{theorem}
  
\begin{proof}
Since (a) implies (b) by Theorem~\ref{thm:bayesrep}, we assume (b) and prove (a).
Applying (iii) $\Rightarrow$ (i) of Theorem~\ref{thm:factorization} to each design $D$, we obtain $f_2^D \ci F_D$ from (R2).
Combining this with (R1), we have, for every design $D$ and every $t \in \mathcal{X}$,
\begin{equation}
\label{eq:linear-indep}
f(t) = k_{t,D}^{\top} G_D^{-1} F_D + f_2^D(t), \qquad f_2^D(t) \ci F_D.
\end{equation}
That is, $f(t)$ is the sum of a linear function of $F_D$ and a residual independent of $F_D$.
In what follows, we use only this representation from (b), together with the Darmois--Skitovich theorem (Theorem~\ref{thm:darmois-skitovich}) stated in the Appendix.

\smallskip
Take distinct $x, t \in \mathcal{X}$.
For the design $\{x\}$, we have $k_{t,\{x\}}^{\top} G_{\{x\}}^{-1} F_{\{x\}} = K(x,t) f(x) / K(x,x)$, so applying \eqref{eq:linear-indep} to the designs $\{x\}$ and $\{t\}$ gives
\begin{align*}
f(t) &= \frac{K(x,t)}{K(x,x)}\, f(x) + f_2^{\{x\}}(t), & f_2^{\{x\}}(t) &\ci f(x), \\
f(x) &= \frac{K(x,t)}{K(t,t)}\, f(t) + f_2^{\{t\}}(x), & f_2^{\{t\}}(x) &\ci f(t).
\end{align*}
Substituting the first equation into the second and rearranging, we obtain
\[
f_2^{\{t\}}(x) = \Big( 1 - \frac{K(x,t)^2}{K(x,x) K(t,t)} \Big) f(x) - \frac{K(x,t)}{K(t,t)}\, f_2^{\{x\}}(t).
\]
Thus $f_2^{\{t\}}(x)$ and $f(t)$ are linear combinations of the two independent random variables $f(x)$ and $f_2^{\{x\}}(t)$, and they are independent by the second equation.
In these two linear combinations, the product of the coefficients of $f(x)$ is
\[
\Big( 1 - \frac{K(x,t)^2}{K(x,x) K(t,t)} \Big) \frac{K(x,t)}{K(x,x)},
\]
and the product of the coefficients of $f_2^{\{x\}}(t)$ is $-K(x,t)/K(t,t)$.
By (A2), $K(x,t) \neq 0$, and since $K$ is strictly positive definite, the determinant $K(x,x) K(t,t) - K(x,t)^2$ of the $2 \times 2$ matrix $\big( K(u,v) \big)_{u,v \in \{x,t\}}$ is positive.
Hence both products of coefficients are nonzero, and by the Darmois--Skitovich theorem, $f(x)$ and $f_2^{\{x\}}(t)$ are both normally distributed.
Since they are independent, the first equation shows that $\big( f(x), f(t) \big)$ is bivariate normal.
In particular, since $\mathcal{X}$ contains at least two points, $f(x)$ is normally distributed for every $x \in \mathcal{X}$.

\smallskip
We show by induction on $n$ that $F_D$ is multivariate normal for every $n \geq 1$ and every design $D$ of size $n$.
The case $n = 1$ follows from the two-point argument above.
Assume that the claim holds for every design of size $n$, and take a design $D'$ of size $n+1$.
Choose a point $t \in D'$ and let $D := D' \setminus \{ t \} = \{ x_1, \ldots, x_n \}$.
By the induction hypothesis and (A2), $F_D \sim N_n(0, \tau^2 G_D)$.
Let $G_D^{1/2}$ denote the positive definite symmetric square root of $G_D$, and set
\[
Z := \tau^{-1} G_D^{-1/2} F_D \sim N_n(0, I_n).
\]
Then the components $Z_1,\ldots,Z_n$ of $Z$ are independent.
Applying \eqref{eq:linear-indep} to the design $D$ gives
\begin{equation}
f(t)=k_{t,D}^{\top}G_D^{-1}F_D+f_2^D(t),
\qquad
f_2^D(t)\ci F_D,
\label{eq:char-D}
\end{equation}
and since $Z$ is a function of $F_D$, the random variables $Z_1, \ldots, Z_n, f_2^D(t)$ are independent.
Next, applying \eqref{eq:linear-indep} to the design $\{ t \}$ and $x_1\in\mathcal X$ gives
\begin{equation}
f(x_1)
=
\frac{K(x_1,t)}{K(t,t)}f(t)+f_2^{\{t\}}(x_1),
\qquad
f_2^{\{t\}}(x_1)\ci f(t).
\label{eq:char-singleton}
\end{equation}
By the definition of $Z$, $F_D=\tau G_D^{1/2}Z$, and since $G_D^{1/2}$ is symmetric,
\begin{equation}
f(x_1)
= e_1^\top F_D = \tau e_1^\top G_D^{1/2}Z = 
\tau\big(G_D^{1/2}e_1\big)^{\top}Z.
\label{eq:char-fx1}
\end{equation}
Substituting $F_D=\tau G_D^{1/2}Z$ into \eqref{eq:char-D}, we obtain
\begin{equation}
f(t) = k_{t,D}^{\top} G_D^{-1} \big( \tau\, G_D^{1/2} Z \big) + f_2^D(t)
= \tau \big( G_D^{-1/2} k_{t,D} \big)^{\top} Z + f_2^D(t).
\label{eq:char-ft}
\end{equation}
Substituting \eqref{eq:char-fx1} and \eqref{eq:char-ft} into \eqref{eq:char-singleton}, we obtain
\begin{align}\label{eq:char-residual}
f_2^{\{t\}}(x_1)
&= f(x_1) - \frac{K(x_1, t)}{K(t,t)}\, f(t) \notag\\
&= \tau \big( G_D^{1/2} e_1 \big)^{\top} Z
- \frac{K(x_1, t)}{K(t,t)} \Big\{ \tau \big( G_D^{-1/2} k_{t,D} \big)^{\top} Z + f_2^D(t) \Big\} \notag\\
&= \tau \Big( G_D^{1/2} e_1 - \frac{K(x_1, t)}{K(t,t)}\, G_D^{-1/2} k_{t,D} \Big)^{\top} Z
- \frac{K(x_1, t)}{K(t,t)}\, f_2^D(t).
\end{align}
Thus, by \eqref{eq:char-ft} and \eqref{eq:char-residual}, $f(t)$ and $f_2^{\{t\}}(x_1)$ are linear combinations of the independent random variables $Z_1,\ldots,Z_n,f_2^D(t)$, while \eqref{eq:char-singleton} shows that $f_2^{\{t\}}(x_1)\ci f(t)$.
In these two linear combinations, the product of the coefficients of $f_2^D(t)$ is $-K(x_1, t)/K(t,t)$, which is nonzero because $K(x_1, t) \neq 0$ by (A2).
Therefore, by the Darmois--Skitovich theorem, $f_2^D(t)$ is normally distributed.
It follows that $\big( Z, f_2^D(t) \big)$, being a vector of independent normal random variables, is multivariate normal, and so is its linear transformation
\[
\big( F_D, f(t) \big) = \Big( \tau\, G_D^{1/2} Z,\ \tau\, k_{t,D}^{\top} G_D^{-1/2} Z + f_2^D(t) \Big).
\]
Since $F_{D'}$ is a rearrangement of the components of this vector, $F_{D'}$ is multivariate normal.

\smallskip
All finite-dimensional distributions of $f$ at distinct points are therefore multivariate normal, and by (A2) their mean is $0$ and their covariance is $\tau^2 K$.
Hence $f \sim GP(0, \tau^2 K)$. \qed
\end{proof} 

\section{Limiting Properties of the Gaussian Process Posterior}
\label{sec:limits}
Throughout this section we assume the model \eqref{eq:model} and the Gaussian process prior \eqref{eq:prior}.
In Sections~\ref{sec:diffuse} and~\ref{sec:infill}, we further assume that $\mathcal{X}$ is compact and that $K$ is continuous.
The posterior distribution is then given by Theorem \ref{thm:bayesrep}.
We now study the limiting behavior of the posterior in three settings.

\subsection{When the prior variance tends to infinity}
\label{sec:diffuse}
We first examine the posterior as the prior variance parameter $\tau^2$ tends to infinity.
Consider the intrinsic decomposition $f = f_1 + f_2$.
As the prior variance tends to infinity, the posterior law of $f_1$ converges to that of a Gaussian process whose mean is the minimum-norm interpolant through the observations, while the distribution of $f_2$ is unaffected by the data, so the variance of $f_2(t)$ diverges whenever $K_2(t,t)>0$ as $\tau^2$ grows.

\begin{theorem}[Diffuse-prior limit]
\label{thm:flatlimit} Assume \eqref{eq:model} and \eqref{eq:prior}. As $\tau^2 \to \infty$, the following hold.
\begin{enumerate}[(i)]
\item (Limit of the coefficients)
\[
\alpha \mid y \;\rightsquigarrow \; N_n\big( G^{-1} y,\; \sigma^2 G^{-2} \big),
\]
and
\[
F \mid y \;\rightsquigarrow\; N_n\big( y,\; \sigma^2 I \big).
\]

\item (Limit of the representer component) \[ f_1(\cdot) \mid y \;\rightsquigarrow\; GP(m_1(t), \sigma^2 C(s,t)), \]
where the convergence $\rightsquigarrow$ is in $C(\mathcal{X})$, and
\begin{align*}
  m_1(t) & = k_t^{\top} G^{-1} y = \sum_{i=1}^n u_i(t)y_i, \\
  C(s, t) & =  k_s^{\top} G^{-2} k_t = \sum_{i=1}^n u_i(s) u_i(t), \\
  u_i(t) & = (G^{-1} k_t)_i, \quad i=1,2, \ldots, n.
\end{align*}

\item (Limit of the posterior mean)
\[
\mathrm{E} \big( f(t) \mid y \big) = \hat{f}_{\tau}(t) = k_t^{\top} (G + \lambda I)^{-1} y
\;\longrightarrow\; k_t^{\top} G^{-1} y, \qquad \forall t \in \mathcal{X}.
\]
\item (Scale invariance of the residual component) For all $\tau^2 > 0$,
\[ \tau^{-1} f_2(\cdot) \mid y \;\sim\;  GP(0, K_2).  \]
\end{enumerate}
\end{theorem}

\subsection{When the design points become dense}
\label{sec:infill}

As the design points become dense, the posterior distributions of $f$ and $f_1^{(n)}$ become close in Wasserstein distance under the conditions below.
For the next theorem we assume an infinite sequence of design points $\{ x_j \}_{j \ge 1} \subset \mathcal{X}$.

\medskip
\noindent {\bf (A3)} The infinite sequence of design points $\{ x_j \}_{j \ge 1}$ consists of distinct points and is dense in $\mathcal{X}$. When $n$ observations are made, the responses $y_i$ are observed at the first $n$ design points $\{x_1, \ldots, x_n \}$. For each $n$, write $y_{1:n}=(y_1,\ldots,y_n)^\top$.
\medskip

For each $n$, let
\[
G_n = \big( K(x_i, x_j) \big)_{i,j=1}^{n}, \qquad
k_t^{(n)} = \big( K(t, x_1), \ldots, K(t, x_n) \big)^{\top},
\]
and let the representer decomposition with respect to the first $n$ design points be
\[
f = f_1^{(n)} + f_2^{(n)}, \qquad
f_1^{(n)} = \sum_{i=1}^{n} \alpha_i^{(n)} K(x_i, \cdot), \qquad
f_2^{(n)} = f - f_1^{(n)},
\]
where
\[
F_n = (f(x_1), \ldots, f(x_n))^\top, \qquad \alpha^{(n)} = G_n^{-1} F_n.
\]
The residual kernel is then $K_2^{(n)}(s,t) = K(s,t) - k_s^{(n)\top} G_n^{-1} k_t^{(n)}$.

For the following theorem, we need one more condition.

\medskip 
\noindent {\bf (A4)} (Mean-square H\"older condition) There exist constants $L > 0$ and $0 < \beta \le 2$ such that
\[
\rho(s,t)^2:=\tau^{-2}\, \mathrm{E}\big[(f(s)-f(t))^2\big] = K(s,s) - 2K(s,t) + K(t,t) \le L^2 \|s-t\|^{\beta}, \qquad s,t \in \mathcal{X}.
\]
\medskip 
Under this condition, $f$ admits a continuous version; in fact, it admits a version whose sample paths are H\"older continuous of every order $\gamma < \beta/2$.

\begin{theorem}[Vanishing of the residual component in the infill limit]
\label{thm:infill} Assume \eqref{eq:model}, \eqref{eq:prior} and (A3). Then the following hold.
\begin{enumerate}[(i)]
\item (Vanishing of the covariance of $f_2$) For each $t \in \mathcal{X}$, the sequence $n
\mapsto K_2^{(n)}(t,t)$ is monotonically nonincreasing and
\[
D_n^2 := \sup_{t \in \mathcal{X}} K_2^{(n)}(t,t) \;\longrightarrow\; 0.
\]
\item (Path-space version) Suppose further that (A4) holds. Then
$\mathrm{E}\, \| f_2^{(n)} \|_{\infty}^2 \to 0$, and for $P_{y_{1:n}}$-almost every $y_{1:n}$,
\[
W_2\Big( \mathcal{L}\big( f \mid y_{1:n} \big),\;
\mathcal{L}\big( f_1^{(n)} \mid y_{1:n} \big) \Big)
\;\le\; \big( \mathrm{E}\, \| f_2^{(n)} \|_{\infty}^2 \big)^{1/2}
\;\longrightarrow\; 0,
\]
where $W_2$ denotes the 2-Wasserstein distance on $\big( C(\mathcal{X}), \| \cdot \|_{\infty} \big)$.
\end{enumerate}
\end{theorem}

Part (i) of Theorem \ref{thm:infill} implies that, as $n \to \infty$,
\[ \sup_{t \in \mathcal{X}} \operatorname{Var} \big(f_2^{(n)}(t)\big) = \sup_{t \in \mathcal{X}} \tau^2 K_2^{(n)}(t,t) \;\longrightarrow\; 0 . \]
That is, both the prior and the posterior variances of the residual component converge to $0$ uniformly in $t$ as the design points become dense.

\subsection{When the prediction point moves away from the data}\label{sec:away} 

We examine the posterior variance when the prediction point $t$ moves away from the data. In this subsection, we assume that $\mathcal{X}$ is unbounded, for example, $\mathcal{X}=\mathbb{R}^p$.
If the kernel $K(t, x)$ satisfies
\[
\lim_{\|t - x\| \to \infty} K(t, x) = 0,
\]
then $\|k_t\| \to 0$ as $\|t\| \to \infty$.

Under the finite-rank models~\eqref{eq:finite-rank}, the posterior distribution of $\alpha$ is Gaussian with some covariance matrix $\Sigma$.
For the RVM, this holds conditional on the estimated precision parameters $a_i$.
Therefore,
\[
\operatorname{Var}\big(f(t) \mid y\big) = k_t^\top \Sigma\, k_t
\le \|\Sigma\|\, \|k_t\|^2 \longrightarrow 0.
\]
Thus, the posterior variance tends to zero as the prediction point moves farther away from the data, which is the deficiency reported by \citet{rasmussen2005healing}.

In contrast, under the GP model, Theorem~\ref{thm:bayesrep} gives $\operatorname{Var}(f(t) \mid y) = k_t^\top U_\lambda k_t + \tau^2 K_2(t,t)$.
Since $K_2(t,t) = K(t,t) - k_t^\top G^{-1} k_t$, we have
\[
\operatorname{Var}\big(f(t) \mid y\big) - \tau^2 K(t,t) \longrightarrow 0.
\]
Thus, the GP posterior variance reverts to the prior variance far from the data, whereas finite-rank models become increasingly confident in such regions.
By Remark~\ref{rem:sor}, the difference between the GP and SoR posterior variances is exactly the residual variance $\tau^2 K_2(t,t)$, and all uncertainty in regions where the data provide no information is contained in the residual component.

\section{Simulation Studies}
\label{sec:simulation}

We illustrate the Bayesian representer theorem through two simulation studies.
In Section~\ref{sec:sim-decomp}, we numerically verify Theorem~\ref{thm:bayesrep} and visualize the two components of the posterior distribution.
In Section~\ref{sec:sim-finiterank}, we investigate how posterior variance changes when the residual component is discarded, as discussed in Section~\ref{sec:away}.

Both studies use the following common setup.
We use the Mat\'ern kernel with smoothness parameter $5/2$ \citep[Section~4.2]{rasmussen2006gaussian},
\[
K(s,t) = \Big( 1 + \frac{\sqrt{5}\,r}{\ell} + \frac{5 r^2}{3 \ell^2} \Big)
\exp\Big( - \frac{\sqrt{5}\,r}{\ell} \Big), \qquad r = |s - t|,
\]
with length-scale $\ell = 0.15$.
This kernel is continuous and strictly positive definite on $\mathbb{R}$.
We set $\tau^2 = 1$ and $\sigma = 0.1$, so that $\lambda = \sigma^2/\tau^2 = 0.01$.
As in Section~\ref{sec:bayesrep}, the hyperparameters $\ell$, $\tau^2$, and $\sigma^2$ are treated as known.

We consider 40 equally spaced points on $[0,1]$, including both endpoints, and sample $n=16$ design points without replacement from the 30 points outside $(0.45,0.70)$.
Thus, the design points leave a gap in the interior of $[0,1]$.
Predictions are made on an equally spaced grid over $[-0.3, 1.3]$.
We divide the prediction points into three regions: the \emph{data region} $[0, 0.45] \cup [0.70, 1]$, the \emph{gap} $(0.45, 0.70)$, and the \emph{extrapolation region} $[-0.3, 0) \cup (1, 1.3]$.

All computations were performed in \texttt{R}. The code is available at \url{https://github.com/jh0h/BRT}.

\subsection{Visualization of the Posterior Decomposition}
\label{sec:sim-decomp}

We generate a dataset at $n$ design points from model~\eqref{eq:model} with the true regression function $f_0(t) = \sin(2\pi t) + 0.5 \cos(5\pi t)$, and compute the posterior distribution on a grid $T$ of equally spaced points over $[-0.3, 1.3]$ with a spacing of $0.005$.
We examine how the relative contributions of the two terms in the posterior variance $k_t^\top U_\lambda k_t + \tau^2 K_2(t,t)$ vary across the three regions.

\begin{figure}[t]
\centering
\includegraphics[width=\textwidth]{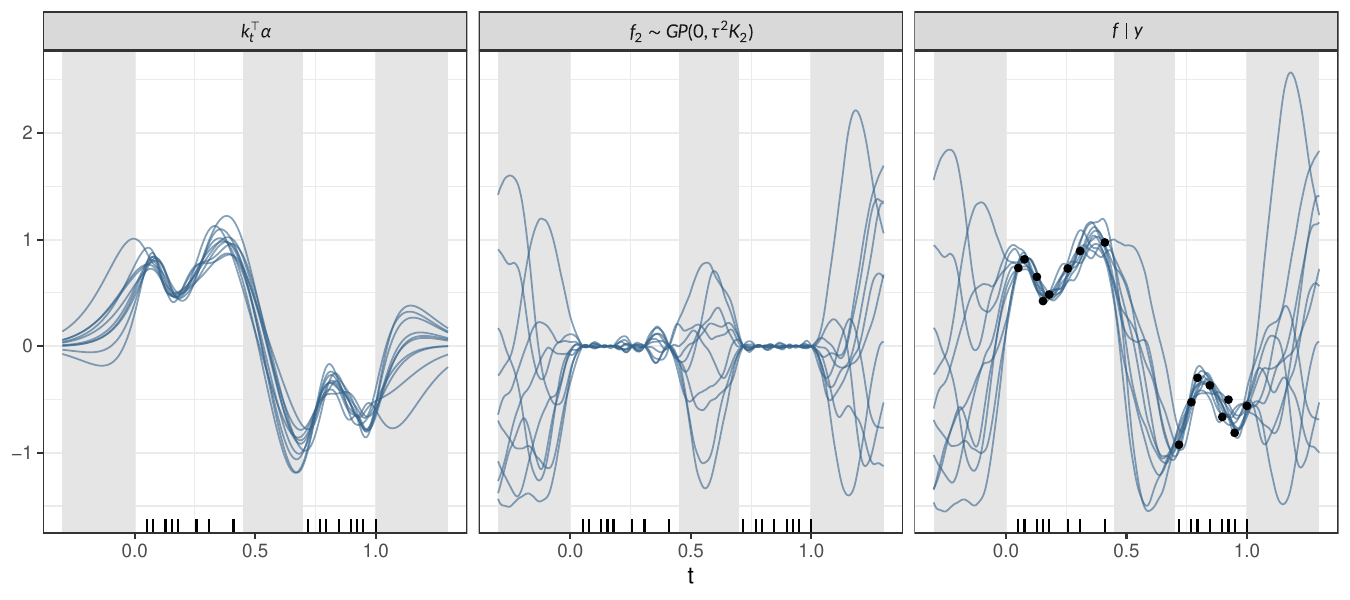}
\caption{Ten samples of the representer component $k_t^\top\alpha$ (left), the residual component $f_2$ (middle), and their sum, the posterior sample $f \mid y$ (right).
The gray shaded areas indicate the gap and extrapolation regions, the tick marks along the bottom of each panel indicate the design points, and the points in the right panel represent the observations.}
\label{fig:sim1-paths}
\end{figure}

Figure~\ref{fig:sim1-paths} displays the last $10$ samples of each component from $5000$ posterior draws.
The representer component $k_t^\top \alpha$ varies across posterior samples mainly near the data and approaches zero as the prediction point moves away from the data.
The residual component $f_2$ is zero at the design points, as shown in Lemma~\ref{lem:decomp}(i), and exhibits small variations between neighboring design points, while its variability increases in the gap and approaches the prior level toward the outer ends of the extrapolation grid.
The posterior sample paths are concentrated near the data and become more dispersed away from the data, approaching the prior level of variability.

\begin{figure}[t]
\centering
\includegraphics[width=\textwidth]{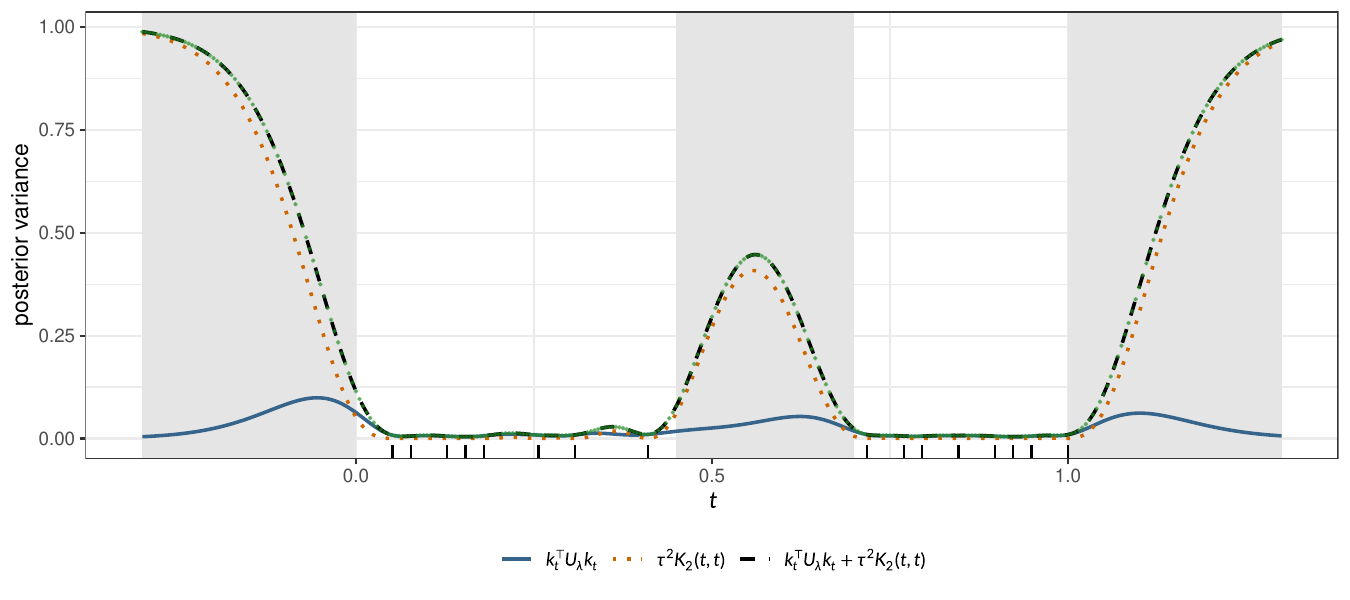}
\caption{Decomposition of the posterior variance into the representer variance term $k_t^\top U_\lambda k_t$ (solid line) and the residual variance term $\tau^2 K_2(t,t)$ (dotted line).
The dashed line represents their sum, and the green points indicate the posterior variance computed using the standard GP formula.
The gray shaded areas indicate the gap and extrapolation regions.}
\label{fig:sim1-variance}
\end{figure}

Figure~\ref{fig:sim1-variance} shows the two components of the posterior variance and their sum, together with the posterior variance computed using the standard GP formula. 
The representer variance term $k_t^\top U_\lambda k_t$ is largest just outside the data region and approaches zero as $t$ moves farther away from the data, whereas $\tau^2 K_2(t,t)$ increases toward the prior variance $\tau^2 K(t,t) = 1$.
This is precisely the mechanism described in Section~\ref{sec:away}.
Thus, models that retain only the representer component lose the dominant part of the posterior variance in regions far from the data.

Table~\ref{tab:sim1-share} reports the average values of the two variance components and the average residual proportion $\tau^2 K_2(t,t) / \{ k_t^\top U_\lambda k_t + \tau^2 K_2(t,t) \}$ over the grid points in each region.
In the data region, the residual variance term is zero at the design points and remains small between them, so most of the posterior variance comes from the representer component.
The average residual proportion in this region is $0.133$.
In contrast, the residual component accounts for an average of $81.0\%$ and $84.9\%$ of the posterior variance in the gap and extrapolation regions, respectively.

\begin{table}[t]
\centering
\caption{Average values of the representer variance term $k_t^\top U_\lambda k_t$
and the residual variance term $\tau^2 K_2(t,t)$ in each region. The last column gives the average of the pointwise residual proportions.}
\label{tab:sim1-share}
\begin{tabular}{lccc}
\hline
Region & $k_t^\top U_\lambda k_t$
       & $\tau^2 K_2(t,t)$ & Residual proportion \\
\hline
Data region          & 0.0095 & 0.0039 & 0.133 \\
Gap                  & 0.0367 & 0.2403 & 0.810 \\
Extrapolation region & 0.0423 & 0.6034 & 0.849 \\
\hline
\end{tabular}
\end{table}

\subsection{Predictive Uncertainty in Finite-Rank Models}
\label{sec:sim-finiterank}

In Section~\ref{sec:away}, we showed that under the finite-rank model $f(t) = \sum_{i=1}^n \alpha_i K(x_i, t)$ with a Gaussian prior on $\alpha$, the posterior variance converges to zero as the prediction point moves away from the data.
\citet{rasmussen2005healing} illustrated in a one-dimensional example that the predictive intervals of the RVM become narrower as the prediction point moves farther away from the relevance vectors.
\citet[Figure~5]{quinonero2005unifying} compared the predictive distributions of several sparse approximations, including SoR, in a one-dimensional example and showed that SoR produces excessively small posterior variances.
Here, we quantitatively examine the effect of this deficiency on predictive inference by comparing the three models discussed in Section~\ref{sec:bayesrep}: GP, SoR, and RVM. For all three models, we fix $\sigma^2$ at its true value.

For the RVM, let $\mathcal{A}$ denote the set of indices of the retained basis functions. The corresponding design points $x_i$, $i\in\mathcal A$, are the relevance vectors. We estimate the precision parameters $a_i$ by type-II maximum likelihood \citep{tipping2001sparse}, starting with all $n$ basis functions and removing those for which $a_i>10^{10}$. Given the estimated precision parameters, let $m$ and $\Sigma$ denote the posterior mean and covariance matrix of the retained coefficients, and let $k_{t,\mathcal A}=(K(x_i,t))_{i\in\mathcal A}$. Then $f(t)\mid y\sim N\big(k_{t,\mathcal A}^{\top}m,\;k_{t,\mathcal A}^{\top}\Sigma k_{t,\mathcal A}\big)$. 


We repeat the following procedure $300$ times.
We sample the design points as described at the beginning of this section. We then jointly draw the values of $f$ from $GP(0,\tau^2 K)$ at the design points and on a prediction grid over $[-0.3,1.3]$ with spacing $0.01$.
We then generate observations $y_i = f(x_i) + \varepsilon_i$.
Since the true function is generated from the prior, the GP model is correctly specified, and the $95\%$ credible interval for $f(t)$ under the GP model has a coverage probability of exactly $0.95$ when averaged over the prior and the data.
Thus, any deviation of the empirical coverage of the GP from $0.95$ is due to Monte Carlo error.

For each model and prediction point, let $\hat m(t)$ and $\hat s(t)^2$ denote the posterior mean and variance of $f(t)$, respectively.
We record whether the $95\%$ pointwise credible interval $\hat m(t) \pm 1.96\,\hat s(t)$ contains $f(t)$, its width, the squared error $(f(t)-\hat m(t))^2$, and the continuous ranked probability score (CRPS) of the Gaussian posterior distribution of $f(t)$ \citep{gneiting2007strictly},
\[
\mathrm{CRPS}\big(N(\hat m,\hat s^2),f\big)
=
\hat s
\Big\{
z\big(2\Phi(z)-1\big)
+2\phi(z)-\frac{1}{\sqrt{\pi}}
\Big\},
\qquad
z=\frac{f-\hat m}{\hat s}.
\]
Here, $\Phi$ and $\phi$ denote the cumulative distribution function and density of the standard normal distribution, respectively, and smaller CRPS values indicate better predictive performance.
We average these measures over the prediction points in each region and across repetitions, and compute the RMSE as the square root of the mean squared error.

\begin{table}[t]
\centering
\caption{Empirical coverage of the $95\%$ pointwise credible intervals, average interval width, RMSE of the posterior mean, and average CRPS across $300$ repetitions for each region.}
\label{tab:sim2}
\begin{tabular}{llcccc}
\hline
Region & Model & Coverage & Width & RMSE & CRPS \\
\hline
Data region & GP  & 0.954 & 0.485 & 0.156 & 0.069 \\
            & SoR & 0.920 & 0.402 & 0.156 & 0.071 \\
            & RVM & 0.669 & 0.243 & 0.176 & 0.090 \\
\hline
Gap         & GP  & 0.957 & 2.087 & 0.542 & 0.292 \\
            & SoR & 0.653 & 0.944 & 0.542 & 0.324 \\
            & RVM & 0.218 & 0.288 & 0.565 & 0.400 \\
\hline
Extrapolation region & GP  & 0.947 & 2.983 & 0.781 & 0.418 \\
                     & SoR & 0.426 & 0.707 & 0.781 & 0.512 \\
                     & RVM & 0.125 & 0.184 & 0.793 & 0.579 \\
\hline
\end{tabular}
\end{table}

\begin{figure}[t]
\centering
\includegraphics[width=\textwidth]{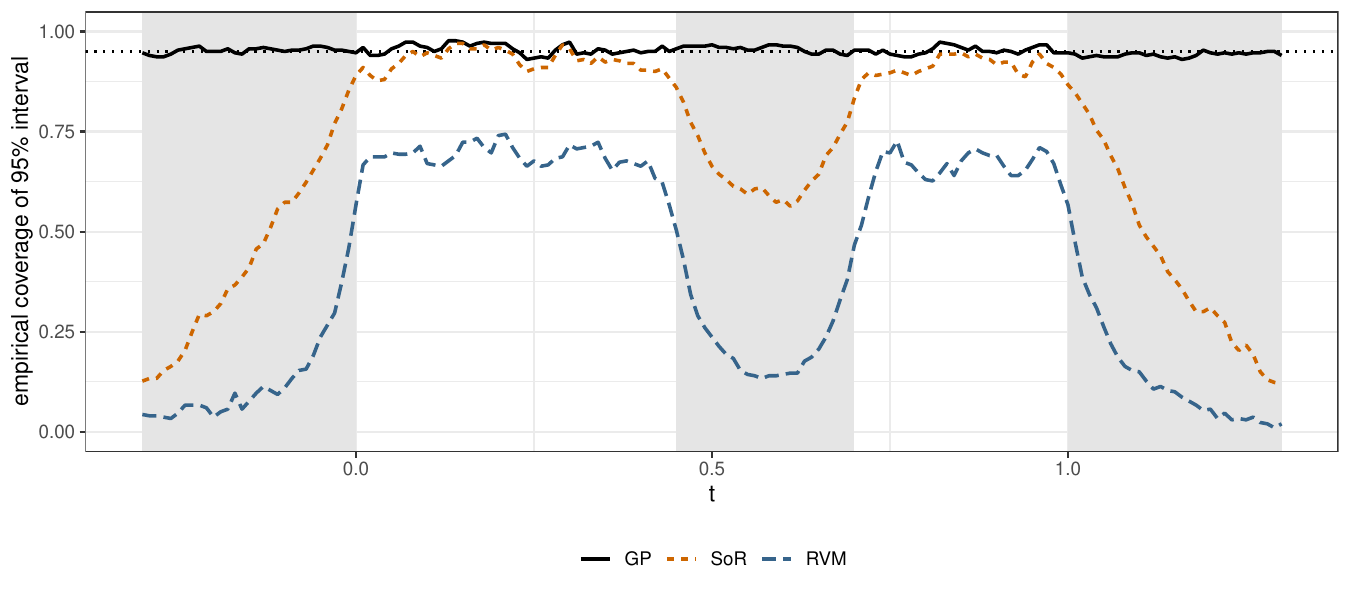}
\caption{Empirical coverage of the $95\%$ pointwise credible intervals at each prediction point across $300$ repetitions.
The dotted line indicates the nominal level of $0.95$, and the gray shaded areas indicate the gap and extrapolation regions.}
\label{fig:sim2-coverage}
\end{figure}

\begin{figure}[t]
\centering
\includegraphics[width=\textwidth]{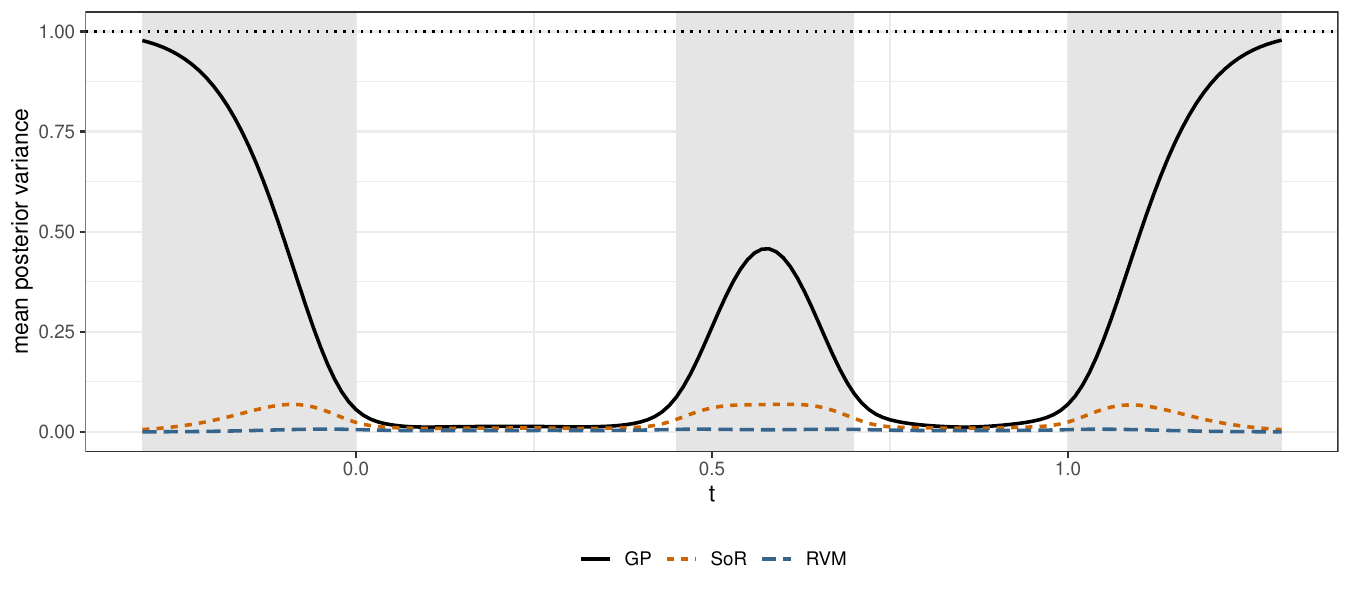}
\caption{Posterior variance of $f(t)$ averaged over $300$ repetitions.
The dotted line indicates the GP prior variance parameter $\tau^2=1$, and the gray shaded areas indicate the gap and extrapolation regions.}
\label{fig:sim2-sd}
\end{figure}

Table~\ref{tab:sim2} summarizes the results, while Figures~\ref{fig:sim2-coverage} and~\ref{fig:sim2-sd} show the empirical coverage and mean posterior variance at each prediction point, respectively.

The empirical coverage of the GP is close to the nominal level of $0.95$ in all three regions. Figure~\ref{fig:sim2-coverage} shows a similar pattern at individual prediction points.
The credible intervals of the GP become wider from the data region to the gap and extrapolation regions, and the posterior variance approaches the prior variance $\tau^2$ far from the data (Figure~\ref{fig:sim2-sd}).
This is due to the residual variance term $\tau^2 K_2(t,t)$, which preserves prior uncertainty in regions where the data provide little information.

Next, the posterior means of the GP and SoR coincide by Theorem~\ref{thm:bayesrep}, so their RMSE values are identical in all regions.
At each prediction point $t$, the GP posterior variance equals the SoR posterior variance plus $\tau^2 K_2(t,t)$.
In the data region, where this term is small, SoR has only a slightly smaller posterior variance, with empirical coverage of $0.920$.
However, the average empirical coverage of SoR is $0.653$ in the gap and $0.426$ in the extrapolation region. At the endpoints of the prediction grid, the pointwise empirical coverage is approximately $0.12$.
The posterior variance of SoR is largest just outside the data region and approaches zero as the prediction point $t$ moves farther away from the data.

The RVM exhibits low coverage even in the data region ($0.669$).
Across simulation replicates, the number of relevance vectors retained ranged from $3$ to $10$, with a median of $6$.
Its posterior variance $k_{t,\mathcal{A}}^\top \Sigma k_{t,\mathcal{A}}$ can be smaller than that of SoR, which may reflect the small number of relevance vectors retained by type-II maximum likelihood. 
The average empirical coverage of the RVM is $0.218$ in the gap and $0.125$ in the extrapolation region.

The GP achieves the lowest average CRPS in all three regions, with the largest differences in the extrapolation region. Since the GP and SoR have identical point predictions, the differences in their CRPS values across all three regions arise entirely from the omitted residual variance. By Theorem~\ref{thm:bayesrep}, adding an independent residual component $f_2$ to the SoR posterior exactly recovers the GP posterior.

\section{Discussion}
\label{sec:discussion}

This paper has shown that, under a Gaussian process prior, the posterior distribution in nonparametric regression factorizes into an $n$-dimensional representer component $f_1 = k_\cdot^\top\alpha$ and a residual component $f_2$ that is not updated by the data; we have called this result the Bayesian representer theorem.
Whereas the classical representer theorem states that the point estimator lies in $\mathrm{span}\{K(x_1,\cdot),\ldots,K(x_n,\cdot)\}$, the Bayesian representer theorem identifies, at the level of the law of the stochastic process, which part of the posterior distribution the data update and which part they leave unchanged.
Taking posterior means, $f_2$ contributes only its prior mean $0$, so the posterior mean coincides with the posterior mean $k_\cdot^\top m_\lambda$ of the representer component, and the classical representer theorem is recovered.
Furthermore, we have shown that, under the regularity conditions (A1) and (A2), the Bayesian representer theorem holds for every design if and only if the prior is a Gaussian process (Theorem~\ref{thm:gaussian-char}).

These results can be extended in several directions.
First, while this paper assumes normally distributed observation errors, Gaussian process priors are widely used in models with non-Gaussian likelihoods, such as classification and count data.
If the likelihood depends on $f$ only through its values $F = G\alpha$ at the design points, the prior independence of $\alpha$ and $f_2$ is unaffected, and hence the posterior factorization $\pi(d\alpha, df_2\mid y) = \pi(d\alpha\mid y)\,\pi(df_2)$ continues to hold.
In this case, however, the posterior distribution of $\alpha$ need not be Gaussian.
The variance decomposition still holds whenever the posterior second moments exist, while the limiting properties require separate investigation.
Second, by the Bayesian representer theorem, the posterior variance splits into the sum of a component $k_t^\top U_\lambda k_t$ updated by the data and a component $\tau^2 K_2(t,t)$ that retains the prior uncertainty.
The posterior computation for the $n$-dimensional coefficient $\alpha$ can therefore be separated from the sampling of the residual process $f_2$, which may lead to efficient algorithms for computing Gaussian process posteriors.
Pathwise sampling \citep{wilson2020efficiently, wilson2021pathwise}, which generates posterior sample paths as the sum of a prior sample path and an update term, is an example of earlier work exploiting the same structure.

\section*{Acknowledgement}
Jaeyong Lee was supported by the National Research Foundation of Korea (NRF) grant funded by the Korea government (MSIT) (No. 2023R1A2C1003050 and RS-2024-00406127). Kyeongwon Lee was supported by the National Research Foundation of Korea (NRF) funded by the Korea government (MSIT) (RS-2026-25486448) and INHA UNIVERSITY Research Grant (2026). Seongmin Kim was supported by the Basic Science Research Program (No. RS-2026-25561016) and the Global - Learning \& Academic research institution for Master's$\cdot$PhD students, and Postdocs (G-LAMP) Program (No. RS-2025-25442252) of the National Research Foundation of Korea (NRF) grant funded by the Ministry of Education.

\newpage 

\appendix
\section{Appendix}

\begin{proof}[Proof of Corollary \ref{cor:postmean}]
Since $f(t) = k_t^{\top} \alpha + f_2(t)$, Theorem \ref{thm:bayesrep} gives
\[
\mathrm{E}\big[ f(t) \mid y \big]
= k_t^{\top}\, \mathrm{E}\big[ \alpha \mid y \big] + \mathrm{E}\big[ f_2(t) \mid y \big]
= k_t^{\top} (G + \lambda I)^{-1} y .
\]
On the other hand, by the representer theorem, the solution to problem \eqref{eq:krr} is of the form $\hat{g} = \sum_{i=1}^{n} c_i K(x_i, \cdot)$, where $c=(c_1,\ldots,c_n)^\top$.
By the reproducing property, $\hat g(x_i) = (Gc)_i$ and $\|\hat g\|_{\mathcal{H}_K}^2 = \sum_{i,j} c_i c_j \langle K(x_i,\cdot), K(x_j,\cdot)\rangle_{\mathcal{H}_K} = c^\top G c$, so the penalized least-squares criterion becomes
\[
\| y - G c \|^2 + \lambda c^{\top} G c .
\]
The minimizer of this criterion with respect to $c$ is $\hat{c} = (G + \lambda I)^{-1} y$.
Hence $\hat{g}(t) = k_t^{\top} (G + \lambda I)^{-1} y$, which coincides with the posterior mean $\hat{f}(t)$. \qed
\end{proof}

\medskip
\noindent For completeness, we state the Darmois--Skitovich theorem,
which is used in the proof of Theorem~\ref{thm:gaussian-char}.
Its proof can be found in \citet[Chapter~3]{kagan1973characterization}.

\begin{theorem}[Darmois--Skitovich]
\label{thm:darmois-skitovich}
Let $\xi_1, \ldots, \xi_m$ be independent real random variables and let $a_j, b_j \in \mathbb{R}$, $j = 1, \ldots, m$.
If $L_1 = \sum_{j=1}^m a_j \xi_j$ and $L_2 = \sum_{j=1}^m b_j \xi_j$ are independent, then $\xi_j$ is normally distributed (possibly with zero variance) for every $j$ with $a_j b_j \neq 0$.
\end{theorem}

\begin{proof}[Proof of Theorem \ref{thm:flatlimit}]
\textit{(i)} By Theorem \ref{thm:bayesrep}, $\alpha \mid y \sim N_n( m_{\lambda}, U_{\lambda} )$, where $m_{\lambda} = (G + \lambda I)^{-1} y$ and $U_{\lambda} = \sigma^2 \big[ G (G + \lambda I) \big]^{-1}$.
As $\tau^2 \to \infty$, we have $\lambda \to 0$, and hence
\[
m_{\lambda} \to G^{-1} y,
\qquad
U_{\lambda} \to \sigma^2 G^{-2}.
\]
Convergence of the characteristic functions then yields $\alpha \mid y \rightsquigarrow N_n( G^{-1} y, \sigma^2 G^{-2} )$.
Since $F=G\alpha$, we have $F\mid y \sim N_n( G m_{\lambda},\, G U_{\lambda} G )$, and as $\tau^2 \to \infty$,
\[
G m_{\lambda} \to GG^{-1}y = y,
\qquad
G U_{\lambda} G
\;\to\; G \sigma^2 G^{-2} G = \sigma^2 I.
\]
Therefore, $F \mid y \rightsquigarrow N_n( y, \sigma^2 I )$.

\textit{(ii)} Define $\Phi: \mathbb{R}^n \to C(\mathcal{X})$ by $(\Phi(c))(t) = k_t^\top c$, $t \in \mathcal{X}$.
Since $K(s,t)$ is continuous, $\Phi(c)$ is a continuous function, and $f_1 = \Phi(\alpha)$.
Moreover, $\Phi$ is linear with $\|\Phi(c) - \Phi(c')\|_\infty \le \sup_{t \in \mathcal{X}} \|k_t\|\, \|c - c'\|$, where $\sup_{t} \|k_t\| < \infty$ because $K$ is continuous on the compact set $\mathcal{X} \times \mathcal{X}$; hence $\Phi$ is continuous.
Let $h : C(\mathcal{X}) \to \mathbb{R}$ be an arbitrary bounded continuous function.
Then $h \circ \Phi : \mathbb{R}^n \to \mathbb{R}$ is also bounded and continuous.
Hence, by (i),
\[
\mathrm{E}\big[ h( f_1 ) \mid y \big]
= \mathrm{E}\big[ ( h \circ \Phi )( \alpha ) \mid y \big]
\;\longrightarrow\;
\mathrm{E}\big[ ( h \circ \Phi )( Z ) \big]
= \mathrm{E}\big[ h( k_{\cdot}^{\top} Z ) \big],
\qquad
Z \sim N_n\big( G^{-1} y,\, \sigma^2 G^{-2} \big).
\]
Since $h$ is arbitrary, $f_1 \mid y \rightsquigarrow k_{\cdot}^{\top} Z $.
The process $k_{\cdot}^{\top} Z \in C(\mathcal{X})$ is a Gaussian process with mean
\[
\mathrm{E}\, k_t^{\top} Z = k_t^{\top} G^{-1} y = m_1(t)
\]
and covariance
\[
\mathrm{Cov}\big( k_s^{\top} Z,\, k_t^{\top} Z \big)
= \sigma^2 k_s^{\top} G^{-2} k_t = \sigma^2 C(s,t).
\]
The basis function representation follows from $u_i(t) = ( G^{-1} k_t )_i$:
\[
m_1(t) = \sum_{i=1}^{n} ( G^{-1} k_t )_i\, y_i = \sum_{i=1}^{n} u_i(t) y_i,
\qquad
\sum_{i=1}^{n} u_i(s) u_i(t)
= ( G^{-1} k_s )^{\top} ( G^{-1} k_t )
= k_s^{\top} G^{-2} k_t = C(s,t).
\]

\textit{(iii)} As $\tau^2 \to \infty$, we have $\lambda \to 0$, and therefore
\[
\hat{f}_{\tau}(t) = k_t^{\top} ( G + \lambda I )^{-1} y
\;\longrightarrow\; k_t^{\top} G^{-1} y,
\qquad \forall t \in \mathcal{X}.
\]

\textit{(iv)} By the invariance of the residual component in Theorem \ref{thm:bayesrep}, $f_2 \mid y \overset{d}{=} f_2 \sim GP( 0, \tau^2 K_2 )$, from which (iv) follows. \qed
\end{proof}

To prove Theorem \ref{thm:infill}, we first establish the following lemmas.
\begin{lemma}\label{lem:HK-continuity} If $K$ is a continuous kernel, then
$\mathcal{H}_K \subset C(\mathcal{X})$.
\end{lemma}
\begin{proof}
Let $h \in \mathcal{H}_K$.
For all $s, t \in \mathcal{X}$, the reproducing property and the Cauchy--Schwarz inequality give
\[
| h(s) - h(t) |
= \big| \langle h,\, K(s, \cdot) - K(t, \cdot) \rangle_{\mathcal{H}_K} \big|
\le \| h \|_{\mathcal{H}_K}\, \rho(s, t),
\]
where
\[
\rho(s,t)^2 := \| K(s,\cdot) - K(t,\cdot) \|_{\mathcal{H}_K}^2
= K(s,s) - 2 K(s,t) + K(t,t).
\]
Since $K$ is uniformly continuous on the compact set $\mathcal{X} \times \mathcal{X}$, we have $\rho(s,t) \to 0$ as $s \to t$, and hence $h$ is continuous.
\qed
\end{proof}

\begin{lemma} \label{lem:projection} Assume the conditions of Theorem \ref{thm:infill}. Let $V_n = \mathrm{span}\{ K(x_1, \cdot), \ldots, K(x_n, \cdot) \}$ and let
$\Pi_n : \mathcal{H}_K \to V_n$ be the orthogonal projection.
Then
  \begin{equation}
K_2^{(n)}(t,t) = \big\| ( I - \Pi_n ) K_t \big\|_{\mathcal{H}_K}^2
= \mathrm{dist}\big( K_t,\, V_n \big)^2 ,
\label{eq:powerfn}
\end{equation}
where $K_t=K(t,\cdot)$.
\end{lemma}
\begin{proof}
For $K_t := K(t, \cdot)$, write $\Pi_n K_t = \sum_{i=1}^{n} c_i K(x_i, \cdot)$.
The orthogonality conditions give, for $j = 1, 2, \ldots, n$,
\begin{align*}
  0 & = \langle K_t - \Pi_n K_t,\, K(x_j, \cdot) \rangle_{\mathcal{H}_K}  \\
  & = \langle K_t, K(x_j, \cdot) \rangle_{\mathcal{H}_K} - \sum_{i=1}^n c_i K(x_i, x_j)
    = K(t, x_j) - \sum_{i=1}^n c_i K(x_i, x_j).
\end{align*}
In matrix form, this reads $G_n c = k_t^{(n)}$, where $c=(c_1,\ldots,c_n)^\top$, and hence $c = G_n^{-1} k_t^{(n)}$.

For any $s, t \in \mathcal{X}$,
\begin{align*}
  \big\langle ( I - \Pi_n ) K_s,\, ( I - \Pi_n ) K_t \big\rangle_{\mathcal{H}_K}
  & = \langle K_s, K_t \rangle_{\mathcal{H}_K} - \langle K_s, \Pi_n K_t \rangle_{\mathcal{H}_K} - \langle \Pi_n K_s, K_t \rangle_{\mathcal{H}_K} + \langle \Pi_n K_s, \Pi_n K_t \rangle_{\mathcal{H}_K} \\
  & = K(s, t) - \langle \Pi_n K_s, \Pi_n K_t \rangle_{\mathcal{H}_K} .
\end{align*}
The second equality follows from the reproducing property and the identities $\langle K_s, \Pi_n K_t \rangle_{\mathcal{H}_K} = \langle \Pi_n K_s, K_t \rangle_{\mathcal{H}_K} = \langle \Pi_n K_s, \Pi_n K_t \rangle_{\mathcal{H}_K}$, which hold because $\Pi_n$ is an orthogonal projection.
Moreover, setting $c_s = (c_{s,1}, \ldots, c_{s, n})^\top = G_n^{-1} k_s^{(n)}$ and $c_t = (c_{t,1}, \ldots, c_{t,n})^\top = G_n^{-1} k_t^{(n)}$, we obtain
\[ \langle \Pi_n K_s, \Pi_n K_t \rangle_{\mathcal{H}_K} = \Big\langle \sum_{i=1}^n c_{s, i} K(x_i, \cdot),\, \sum_{j=1}^n c_{t, j} K(x_j, \cdot) \Big\rangle_{\mathcal{H}_K} = c_s^\top G_n c_t = k_s^{(n)\top} G_n^{-1} k_t^{(n)} . \]
Combining these, we arrive at
\begin{equation}\label{eq:K-projection}
  \big\langle ( I - \Pi_n ) K_s,\, ( I - \Pi_n ) K_t \big\rangle_{\mathcal{H}_K}
= K(s,t) - k_s^{(n)\top} G_n^{-1} k_t^{(n)}
= K_2^{(n)}(s,t) .
\end{equation}
Setting $s = t$ in \eqref{eq:K-projection} and noting that $\| (I - \Pi_n) K_t \|_{\mathcal{H}_K} = \mathrm{dist}(K_t, V_n)$ by the projection theorem yields \eqref{eq:powerfn}.
\qed
\end{proof}

For a pseudo-metric $d$ on $\mathcal{X}$ and $\varepsilon > 0$, the covering number $N(\mathcal{X}, d, \varepsilon)$ is the minimal number of closed $d$-balls of radius $\varepsilon$, with centers in $\mathcal{X}$, needed to cover $\mathcal{X}$.

\begin{lemma} \label{lem:covering-number}
Let $\mathcal{X} \subset \mathbb{R}^p$ be compact.
Then there exists a constant $C > 0$, depending only on $p$ and $\mathcal{X}$, such that
  \[ N(\mathcal{X}, \|\cdot\|, \delta) \le C \delta^{-p}, \qquad 0 < \delta \le 1 . \]
\end{lemma}

\begin{proof}
Since $\mathcal{X}$ is compact, it is contained in a cube $Q$ with side length $D > 0$.
Let $0 < \delta \le 1$.

First suppose $\delta \le D\sqrt{p}$.
Partition $Q$ into subcubes of side length $\delta/\sqrt{p}$; the number of subcubes is at most
\[
\Big\lceil \frac{D\sqrt{p}}{\delta} \Big\rceil^p \le \Big( \frac{2D\sqrt{p}}{\delta} \Big)^p ,
\]
where we used $\lceil x \rceil \le 2x$ for $x \ge 1$.
Each subcube has diameter $\delta$.
For every subcube that intersects $\mathcal{X}$, choose a point of $\mathcal{X}$ in it; the closed ball of radius $\delta$ centered at this point contains the whole subcube.
These balls cover $\mathcal{X}$, and hence $N(\mathcal{X}, \|\cdot\|, \delta) \le (2D\sqrt{p})^p \delta^{-p}$.

If $\delta > D\sqrt{p}$, then $\operatorname{diam}(\mathcal{X}) \le D\sqrt{p} < \delta$, so a single ball suffices and $N(\mathcal{X}, \|\cdot\|, \delta) = 1 \le \delta^{-p}$.

Therefore the claim holds with $C := \max\{1, (2D\sqrt{p})^p\}$.
\qed
\end{proof}

\begin{proof}[Proof of Theorem \ref{thm:infill}]
\textit{(i)} We first show that $K_2^{(n)}(t, t) \downarrow 0$ for each fixed $t \in \mathcal{X}$.
Since $V_n \subset V_{n+1}$, Lemma \ref{lem:projection} implies that the sequence $n \mapsto K_2^{(n)}(t,t)$ is nonincreasing.
Let $V_{\infty} = \overline{\mathrm{span}}\{ K(x_j, \cdot) : j \ge 1 \}$ and let $\Pi_\infty: \mathcal{H}_K \to V_\infty$ be the orthogonal projection.
Since the subspaces $V_n$ are increasing and $\bigcup_n V_n$ is dense in $V_\infty$, for any $\varepsilon > 0$ there exist $N \in \mathbb{N}$ and $v \in V_N$ such that $\|\Pi_\infty K_t - v\| < \varepsilon$.
Since $K_t - \Pi_\infty K_t \perp V_\infty$, for $n \ge N$ we have
\begin{align*}
  \operatorname{dist}(K_t, V_\infty)^2 & \le \operatorname{dist}(K_t, V_n)^2 \le \|K_t - v\|^2 \\
  & = \| \Pi_\infty (K_t - v) \|^2 + \| (K_t - v) - \Pi_\infty (K_t - v) \|^2 \\
  & = \| \Pi_\infty K_t - v \|^2 + \| K_t - \Pi_\infty K_t \|^2 < \operatorname{dist}(K_t, V_\infty)^2 + \varepsilon^2 .
\end{align*}
Here the second inequality holds because $v \in V_N \subset V_n$, and the first equality follows from the projection theorem in Hilbert spaces.
Hence
\[
K_2^{(n)}(t,t) \;\downarrow\; \mathrm{dist}\big( K_t,\, V_{\infty} \big)^2 .
\]
We now show that $\mathrm{dist}( K_t, V_{\infty} ) = 0$.
If $h \in V_{\infty}^{\perp}$, then by the reproducing property $h(x_j) = \langle h, K(x_j, \cdot) \rangle_{\mathcal{H}_K} = 0$ for all $j \ge 1$.
By Lemma \ref{lem:HK-continuity}, $h$ is continuous, and since $\{ x_j \}_{j \ge 1}$ is dense in $\mathcal{X}$, we conclude that $h \equiv 0$.
Thus $V_{\infty}^{\perp} = \{ 0 \}$, and since $V_\infty$ is closed, $V_{\infty} = \mathcal{H}_K$.
As $K_t \in \mathcal{H}_K = V_{\infty}$, it follows that $\mathrm{dist}( K_t, V_{\infty} ) = 0$; that is, $K_2^{(n)}(t,t) \downarrow 0$ for each $t \in \mathcal{X}$.
For each $n$, the function $t \mapsto K_2^{(n)}(t,t) = K(t,t) - k_t^{(n)\top} G_n^{-1} k_t^{(n)}$ is continuous by the continuity of $K$.
Thus $\{K_2^{(n)}(\cdot,\cdot)\}_n$ restricted to the diagonal is a nonincreasing sequence of continuous functions on the compact space $\mathcal{X}$ converging pointwise to the continuous function $0$, and by Dini's theorem the convergence is uniform.
Therefore $D_n^2 = \sup_{t} K_2^{(n)}(t,t) \to 0$.

\textit{(ii)} Let $g_n := \tau^{-1} f_2^{(n)}$, which is a centered Gaussian process with covariance function $K_2^{(n)}$ and continuous sample paths, and let $\rho_n$ be its canonical pseudometric, $\rho_n(s,t)^2 = \mathrm{E}\big[( g_n(s) - g_n(t) )^2\big]$.
By \eqref{eq:K-projection},
\[
\rho_n(s,t)^2
= K_2^{(n)}(s,s) - 2 K_2^{(n)}(s,t) + K_2^{(n)}(t,t)
= \big\| ( I - \Pi_n ) ( K_s - K_t ) \big\|_{\mathcal{H}_K}^2
\le \| K_s - K_t \|_{\mathcal{H}_K}^2
= \rho(s,t)^2 .
\]
Since this inequality holds for every $n$,
\[ \sup_{n \ge 1} \rho_n(s,t) \le \rho(s,t) . \]
Consequently, for any $\varepsilon > 0$ and $n \ge 1$, the covering numbers satisfy
\[
N\big( \mathcal{X},\, \rho_n,\, \varepsilon \big)
\le N\big( \mathcal{X},\, \rho,\, \varepsilon \big) .
\]
By (A4), $\rho(s,t) \le L \| s - t \|^{\beta/2}$; enlarging $L$ if necessary, we may assume $L \ge 1$.
Then $(\varepsilon/L)^{2/\beta} \le 1$ for $0 < \varepsilon \le 1$, and Lemma \ref{lem:covering-number} yields a constant $C \ge 1$ such that
\[
N\big( \mathcal{X},\, \rho,\, \varepsilon \big)
\le N\Big( \mathcal{X},\, \| \cdot \|,\, ( \varepsilon / L )^{2/\beta} \Big)
\le C ( \varepsilon / L )^{-2p/\beta}
< \infty, \qquad 0 < \varepsilon \le 1 .
\]
Therefore,
\begin{equation} \label{eq:covering-integral}
  \begin{split}
  \int_0^{1}
\sqrt{ \log N( \mathcal{X}, \rho, \varepsilon ) }\, d\varepsilon & \le \int_0^{1}
\sqrt{ \log C + \frac{2p}{\beta} \log L - \frac{2p}{\beta} \log \varepsilon }\, d\varepsilon \\
& \le \int_0^{1}
\Big( \sqrt{ \log C + \frac{2p}{\beta} \log L } + \sqrt{ - \frac{2p}{\beta} \log \varepsilon } \Big)\, d\varepsilon \\
& = \sqrt{ \log C + \frac{2p}{\beta} \log L } + \sqrt{\frac{2p}{\beta}} \int_0^1 \sqrt{ \log (1/\varepsilon) }\, d\varepsilon \\
& = \sqrt{ \log C + \frac{2p}{\beta} \log L } + \sqrt{\frac{2p}{\beta}}\, \Gamma(3/2) < \infty .
\end{split}
\end{equation}
Here the second inequality uses $\sqrt{a + b} \le \sqrt{a} + \sqrt{b}$ for $a, b \ge 0$ (note that $\log C + \frac{2p}{\beta} \log L \ge 0$), and the last equality follows from the change of variables $\varepsilon = e^{-u}$.

On the other hand, for any $s, t$ we have $\rho_n(s,t)^2 \le 2 K_2^{(n)}(s,s) + 2 K_2^{(n)}(t,t) \le 4 D_n^2$, so $\mathcal{X}$ is contained in a single closed $\rho_n$-ball of radius $2 D_n$.
Hence, for $\varepsilon \ge 2 D_n$,
\begin{equation} \label{eq:covering-number-one}
  N( \mathcal{X}, \rho_n, \varepsilon ) = 1 .
\end{equation}

By Dudley's inequality \citep{gine2021mathematical}, there exists a universal constant $C_0 > 0$ such that
\begin{align*}
  \mathrm{E} \sup_{t \in \mathcal{X}} g_n(t) & \le C_0 \int_0^{\infty} \sqrt{ \log N\big( \mathcal{X},\, \rho_n,\, \varepsilon \big) }\, d\varepsilon \\
& = C_0 \int_0^{2 D_n} \sqrt{ \log N\big( \mathcal{X},\, \rho_n,\, \varepsilon \big) }\, d\varepsilon \\
& \le C_0 \int_0^{2 D_n} \sqrt{ \log N\big( \mathcal{X},\, \rho,\, \varepsilon \big) }\, d\varepsilon
=: \eta_n .
\end{align*}
Here the equality follows from \eqref{eq:covering-number-one}.
Moreover, by \eqref{eq:covering-integral} the integrand is integrable on $[0,1]$, and since $D_n \to 0$, we have $\eta_n \to 0$.

Since $g_n$ is a centered Gaussian process, $-g_n$ has the same distribution as $g_n$.
Moreover, $g_n(x_1) = \tau^{-1} f_2^{(n)}(x_1) = 0$, so that $\sup_t g_n(t) \ge 0$ and $\sup_t \big( -g_n(t) \big) \ge 0$.
Hence
\[
\| g_n \|_{\infty}
= \max\Big\{ \sup_{t} g_n(t),\; \sup_{t} \big( - g_n(t) \big) \Big\}
\le \sup_{t} g_n(t) + \sup_{t} \big( - g_n(t) \big),
\]
and therefore $\mathrm{E} \| g_n \|_{\infty} \le 2 \eta_n$.

Furthermore, $\|g_n\|_\infty = \sup_{(t,\epsilon) \in \mathcal{X}\times\{\pm 1\}} \epsilon\, g_n(t)$ is the supremum of the centered Gaussian process $(t, \epsilon) \mapsto \epsilon\, g_n(t)$, whose maximal marginal variance is $\sup_t K_2^{(n)}(t,t) = D_n^2$.
Hence, by the Borell--TIS inequality \citep{gine2021mathematical},
\[
\mathbb{P}\big( \big|\|g_n\|_\infty - \mathrm{E}\|g_n\|_\infty\big| > u \big) \le 2 e^{-u^2/(2D_n^2)}, \qquad u > 0 .
\]
Consequently,
\begin{align*}
  \operatorname{Var}\|g_n\|_\infty & = \int_0^\infty 2u\, \mathbb{P}\big( \big|\|g_n\|_\infty - \mathrm{E}\|g_n\|_\infty\big| > u \big)\, du \\
  & \le \int_0^\infty 4u\, e^{-u^2/(2D_n^2)}\, du = 4D_n^2 ,
\end{align*}
where the last equality follows from the change of variables $v = u^2/(2D_n^2)$.
Therefore,
\[
\mathrm{E}\,\|g_n\|_\infty^2 = \big(\mathrm{E}\,\|g_n\|_\infty\big)^2 + \operatorname{Var}\|g_n\|_\infty \le 4\eta_n^2 + 4D_n^2 \;\longrightarrow\; 0 .
\]
Since $f_2^{(n)} = \tau g_n$, we obtain $\mathrm{E}\, \| f_2^{(n)} \|_{\infty}^2 = \tau^2\, \mathrm{E}\, \| g_n \|_{\infty}^2 \to 0$.

Finally, given $y_{1:n}$, the pair $\big(f, f_1^{(n)}\big)$ is a coupling of $\mathcal{L}(f \mid y_{1:n})$ and $\mathcal{L}(f_1^{(n)} \mid y_{1:n})$.
Since $W_2$ is the infimum over all such couplings, and since $f_2^{(n)} = f - f_1^{(n)}$ is independent of $y_{1:n}$,
\[
W_2\Big( \mathcal{L}\big( f \mid y_{1:n} \big),\;
\mathcal{L}\big( f_1^{(n)} \mid y_{1:n} \big) \Big)^2
\le \mathrm{E} \Big[ \| f_2^{(n)} \|_\infty^2 \,\Big|\, y_{1:n} \Big]
= \mathrm{E}\, \| f_2^{(n)} \|_\infty^2
= \tau^2\, \mathrm{E}\, \| g_n \|_{\infty}^2 .
\]
This completes the proof.
\qed
\end{proof}

\bibliographystyle{plainnat}  
\bibliography{BRT}  

\end{document}